\documentclass[a4paper,11pt]{article}
\usepackage[a4paper,left=25mm,right=25mm,top=25mm,bottom=25mm]{geometry}
\usepackage{setspace}
\usepackage{hyperref,graphicx} % Required for inserting images
\usepackage{xcolor}
\definecolor{darkgreen}{RGB}{0,100,0}
\hypersetup{colorlinks=true, citecolor=darkgreen}
\hypersetup{
	colorlinks=true,
	citebordercolor=darkgreen,
	linkbordercolor=red,
	urlbordercolor=cyan,
}
\usepackage{amssymb,amsthm}
\usepackage{mathtools}
\usepackage{ascmac}
\usepackage{graphicx}
\usepackage{color}
\usepackage{algpseudocode}
\usepackage{algorithm}
\usepackage{multicol,multirow}
\usepackage{boites}
\usepackage{framed}
\usepackage{setspace}
\usepackage{booktabs}

\theoremstyle{plain}
\newtheorem{theorem}{Theorem}

\newtheorem{lemma}[theorem]{Lemma}

\theoremstyle{definition}

\theoremstyle{remark}
\newtheorem{remark}[theorem]{Remark}

\numberwithin{theorem}{section}
\numberwithin{equation}{section}
\definecolor{deeppink}{HTML}{ff1493}
\definecolor{royalblue}{HTML}{4169e1}
\definecolor{gainsboro}{HTML}{dcdcdc}

\title{
\emph{A nonlinear differential inequality and its applications to the error analysis of LDG methods}
}
\author{
Yutaro Himeki\thanks{Graduate School of Mathematical Sciences, The University of Tokyo, Komaba 3-8-1, Meguro-ku, Tokyo 153-8914, Japan. \texttt{yutaro.himeki@gmail.com}}
\quad and \quad 
 Norikazu Saito\thanks{Graduate School of Mathematical Sciences, The University of Tokyo, Komaba 3-8-1, Meguro-ku, Tokyo 153-8914, Japan. \texttt{norikazu@g.ecc.u-tokyo.ac.jp}}
}

\date{\today}

\begin{document}

\maketitle

%%%
%%% abstract
%%% 
\begin{abstract}
We establish an estimate for a class of nonlinear
differential inequalities involving a small parameter,
which frequently arise in the error analysis of
numerical methods for nonlinear partial differential
equations.
By combining a bootstrap argument with Gronwall's
inequality, we derive the desired estimate under an
explicit condition on the small parameter and the
exponents appearing in the nonlinear differential
inequality.
Both the sufficient condition for the size of the small parameter and the resulting bound are given quantitatively.
As applications, we revisit the error analyses of
existing local discontinuous Galerkin (LDG) methods
for the Burgers--Poisson equation, the Novikov equation,
and Fornberg--Whitham--type equations.
Our result provides a unified and simpler approach
to deriving the error estimates and clarifies
certain steps in the proofs given in the literature
that appear to be insufficiently justified.
In addition, we establish optimal-order approximation
error estimates for the central Gauss--Radau projection
under an additional global regularity assumption.
\end{abstract}



%65M60	Finite element, Rayleigh–Ritz and Galerkin methods	
%65M15	Error bounds for initial value and initial-boundary value problems involving PDEs	
%34A40	Differential inequalities involving functions of a single variable

%%%
%%%
%%%
\section{Introduction}
\label{sec:intro}

The local discontinuous Galerkin (LDG) method is a class of discontinuous Galerkin (DG) methods for partial differential equations (PDEs) involving higher-order derivatives. 
Its basic idea is to rewrite the original equation as a system of first-order equations by introducing auxiliary variables and then to apply a DG discretization with appropriately designed numerical fluxes that allow the auxiliary variables to be eliminated locally. The LDG method was introduced by Cockburn and Shu \cite{MR1655854} as an extension of the DG method for hyperbolic conservation laws to time-dependent convection-diffusion systems. The method was subsequently extended to PDEs involving higher-order spatial derivatives, including nonlinear dispersive wave equations \cite{MR1921677, Yan2002LocalDG}. For a comprehensive review of LDG methods, we refer to Xu and Shu \cite{MR2673127}.

The LDG methods have been developed and analyzed for several nonlinear wave equations, such as the Camassa--Holm equation \cite{MR2399405}, the Burgers--Poisson equation \cite{liu2015local}, the Fornberg--Whitham--type equations \cite{zhang2021}, and the Novikov equation \cite{tao2025local}. In those works, 
considerable attention has been devoted to the construction
of numerical schemes that take into account the discrete
conservation or dissipation of quantities associated with
the underlying equations, as well as to their error analysis.

This paper is directly motivated by the works \cite{liu2015local,tao2025local,zhang2021}. Therefore, we briefly review those works below.  

The work \cite{liu2015local} by H. Liu and N. Ploymaklam proposed
an LDG method for the Burgers--Poisson equation
that combines high-order accuracy with the conservation
of momentum and energy.
For sufficiently smooth solutions, they established
an error estimate of order $O(h^{k+1})$ when the degree
$k$ of the piecewise polynomials is even.

Tao, Chang, Liu and Shu's paper~\cite{tao2025local} proposed
an LDG method for the Novikov equation, which involves
cubic nonlinear terms with higher-order derivatives.
By introducing correction terms into the numerical fluxes,
they constructed a scheme possessing discrete $H^1$ stability.
Furthermore, for sufficiently smooth solutions,
they derived an error estimate without imposing
an a priori assumption on the magnitude of the error.

Zhang, Xu and Shu~\cite{zhang2021} proposed
energy-dissipative and energy-conservative LDG methods
for Fornberg--Whitham--type equations and provided
error estimates.
In particular, for the dissipative scheme,
they established error estimates of order
$O(h^{k+1})$ or $O(h^{k+1/2})$, depending on the degree
of the nonlinear term, whereas for the conservative
scheme, they established an error estimate
of order $O(h^k)$.

In these studies, different techniques are employed
to derive the error equations and estimate individual
error terms, depending on the nonlinear structure
of the underlying equations and the choice of
numerical fluxes.
On the other hand, at the final stage of the error analysis,
a nonlinear differential inequality of the following
form commonly arises as a consequence of the inverse
inequalities in finite element spaces and the estimates
of nonlinear terms:
\begin{equation}
    A'(t)
    \le
    c_1
    \left(
        c_0h^\nu
        +
        A(t)
        +
        h^{-\alpha}A(t)^{r/2}
    \right).
    \label{eq:introduction-differential-inequality}
\end{equation}
Here, $A(t)$ is a nonnegative function associated
with the error between the numerical solution
and an appropriate projection, and $h$ denotes
the spatial mesh size. 
Moreover, we assume that $\alpha\ge 0$ and $r>2$,
and that $c_0$ and $c_1$ are positive constants
independent of $h$ and $t$.

Since this differential inequality contains a nonlinear term whose coefficient may involve a negative power of
$h$, the standard Gronwall inequality
cannot be applied directly.
Therefore, to establish the desired error estimate,
it is necessary to appropriately control the growth
of the nonlinear term and to clarify the relationship
between the convergence order of the initial error
and the exponents appearing in the nonlinear term.
Although such differential inequalities have been
treated individually in the error analyses of previous
studies, it is worthwhile to explicitly identify,
in a general form, the conditions under which
the desired estimates can be established. In fact, we believe that, in the three papers cited above, the derivation of the desired error estimates from the differential inequalities is not sufficiently justified. (We provide specific comments on this point in Appendix \ref{sec:di-ap}.)

The purpose of this paper is to provide a unified approach to deriving error estimates from the differential inequality \eqref{eq:introduction-differential-inequality} above and to apply it to the error analysis of the LDG methods. In doing so, we also establish quantitative conditions on how small the mesh size must be in relation to the parameters involved. More precisely, setting
\[
    \alpha_\ast
    =
    \frac{\alpha}{r-2},
\]
we show that, under the condition
\[
    \frac{\nu}{2}-\alpha_\ast>0,
\]
if the initial value satisfies $A(0)\le c_2h^\nu$,
then, for sufficiently small $h$,
the estimate
\begin{equation*}
    \sup_{0\le t\le T}A(t)
    \le Ch^\nu
    \label{eq:introduction-main-result}
\end{equation*}
holds, where $C$ denotes a positive constant depending only on $T$, $c_0$, $c_1$ and $c_2$; see Lemma~\ref{thm:bootstrap}. 

As applications, we revisit the error analyses
of existing LDG methods for the Burgers--Poisson
equation, the Novikov equation, and
Fornberg--Whitham--type equations
\cite{liu2015local,tao2025local,zhang2021},
and show that the respective error estimates
can be derived in a unified manner by applying Lemma~\ref{thm:bootstrap}. 

Although we deal explicitly with only the three equations mentioned above, the technique proposed in this paper does not rely on the specific structure of the individual PDEs or numerical schemes and can therefore be applied to the error analysis of numerical methods for a wide range of other nonlinear PDEs.

Two important remarks are in order.
\begin{enumerate}
    \item In the error analysis of LDG methods for the Burgers--Poisson system, the Novikov equation, and the Fornberg--Whitham--type equations, differential inequalities of the form \eqref{eq:introduction-differential-inequality} have essentially already been established in the previous studies \cite{liu2015local,tao2025local,zhang2021}.
However, in keeping with our objective of presenting the error analysis in as unified a manner as possible, we revisit the derivation of these inequalities within our own framework.

\item 
The aim of this study is not to improve the error estimates established in previous studies \cite{liu2015local, tao2025local,zhang2021}, at least in terms of the order of convergence with respect to the mesh parameter $h$, but rather to provide a unified and simpler approach to their proofs. The theoretical results have already been extensively validated through numerical experiments in the previous studies. Although we have also conducted extensive numerical experiments to verify these results, our numerical findings are essentially the same as those reported in the literature. We therefore do not present numerical verification of the error estimates in this paper.
\end{enumerate}

\medskip

The remainder of this paper is organized as follows.

First, in Section~\ref{sec:di}, we present our main result concerning the key differential inequality (Lemma~\ref{thm:bootstrap}).
Since this result is based on inequalities, there remains a concern that the resulting bounds may be overly pessimistic.
We demonstrate through numerical examples, however, that our estimates are sufficiently sharp.

In Section~\ref{sec:dg}, we introduce the standard framework and notation for DG methods.
We also summarize several projection operators and the associated approximation error estimates that play an important role in the subsequent error analysis.
In doing so, we encounter some results for which the proofs in the existing literature appear to be incomplete.
For these results, we provide complete proofs rather than merely referring to the literature.

In the subsequent Sections~\ref{sec:bp}, \ref{sec:nov}, and \ref{sec:fw}, we present applications of the key lemma (Lemma \ref{thm:bootstrap}) to the error analysis.
More specifically, we consider the Burgers--Poisson equation in Section \ref{sec:bp}, the Novikov equation in Section \ref{sec:nov}, and the Fornberg--Whitham--type equation in Section \ref{sec:fw}.

In Appendices \ref{sec:di-ap} and \ref{app:D1}, we discuss the aforementioned issues in the existing analyses.
In Appendices \ref{ap:l34} and \ref{ap:central}, we address the issues concerning the approximation error estimates for the projection operators and provide improved proofs.

\section{A nonlinear differential inequality}
\label{sec:di}

\subsection{The key lemma}
\label{sec:lemma}

The following lemma plays a crucial role in deriving the error estimates for the LDG method studied in this paper. It combines a bootstrap argument with Gronwall's inequality to deal with a nonlinear differential inequality.

\begin{lemma}\label{thm:bootstrap}
Let $\alpha \ge 0$ and $r>2$, and set $\alpha_\ast=\alpha/(r-2)$.  
Let $\nu\in\mathbb{R}$ satisfy
${\nu}/{2}-\alpha_\ast>0$. Let $T>0$ and $h>0$.
Suppose that $A\in C^1([0,T])$ satisfies
\begin{gather}
    A(t)\ge 0,
    \qquad 0\le t\le T, \label{eq:bootstrap-initial0}\\
    A'(t)
    \le
    c_1
    \left(
        c_0h^\nu
        +
        A(t)
        +
        h^{-\alpha}A(t)^{r/2}
    \right),
    \qquad 0\le t\le T,
    \label{eq:bootstrap-differential}\\
    A(0)\le c_2h^\nu,
    \label{eq:bootstrap-initial}
\end{gather}
where $c_0,c_1>0$ and $c_2\ge0$ are constants independent of
$h$ and $t$.

Assume further that $h$ is sufficiently small to satisfy
\begin{equation}
    (\tilde{c}+1)^{\frac{r-2}{2}}
    h^{(r-2)\left(\frac{\nu}{2}-\alpha_\ast\right)}
    \le 1,
    \label{eq:bootstrap-smallness}
\end{equation}
where
\begin{equation}
    \tilde{c}
    =
    c_2e^{2c_1T}
    +
    \frac{c_0}{2}
    \left(
        e^{2c_1T}-1
    \right).
    \label{eq:bootstrap-constant}
\end{equation}

Then the following estimate holds:
\begin{equation}
    A(t)
    \le
    \tilde{c}h^\nu,
    \qquad 0\le t\le T.
    \label{eq:bootstrap-conclusion}
\end{equation}
\end{lemma}

\begin{proof}
The proof is divided into two steps. 

\noindent \emph{Step 1.} We show that
\begin{equation}
    A(t)
    <
    (\tilde{c}+1)h^\nu,
    \qquad 0\le t\le T.
    \label{eq:bootstrap-intermediate}
\end{equation}
Set $M=\tilde{c}+1$. 
The function $A(t)$ is continuous, and it follows from
\eqref{eq:bootstrap-initial} and
\eqref{eq:bootstrap-constant} that
\[
    A(0)\le c_2h^\nu<Mh^\nu.
\]

Suppose, for contradiction, that there exists
$t^\ast\in(0,T]$ such that
\begin{equation}
    A(t^\ast)=Mh^\nu,
    \label{eq:bootstrap-first-contact}
\end{equation}
where $t^\ast$ is the first time at which this equality holds.

Then we have
\[
    A(t)<Mh^\nu,
    \qquad 0\le t<t^\ast.
\]
Hence, for $0\le t\le t^\ast$, we obtain
\begin{align*}
    h^{-\alpha}A(t)^{r/2}
    %&=h^{-\alpha}A(t) A(t)^{\frac{r-2}{2}}\\
    &\le
    h^{-\alpha}A(t)
    \left(Mh^\nu\right)^{\frac{r-2}{2}}\\
    %&=
    %h^{-\alpha+\frac{\nu}{2}(r-2)}M^{\frac{r-2}{2}}A(t)\\
    &=
    h^{(r-2)\left(
        \frac{\nu}{2}-\alpha_\ast
    \right)}
    M^{\frac{r-2}{2}}A(t)\le A(t),
\end{align*}
where the last inequality follows from
\eqref{eq:bootstrap-smallness}.

Therefore, by \eqref{eq:bootstrap-differential},
we obtain
\begin{align*}
    A'(t)
    &\le
    c_1\left(
        c_0h^\nu+A(t)+A(t)
    \right)\\
    &=
    2c_1A(t)+c_0c_1h^\nu,
    \qquad 0\le t\le t^\ast.
\end{align*}

Setting
\[
    B(t)=e^{-2c_1t}A(t),
\]
we have
\begin{equation*}
    B'(t)
    %&=e^{-2c_1t}\left(A'(t)-2c_1A(t)\right)\\
    %&
    \le
    e^{-2c_1t}c_1c_0h^\nu,
    \qquad 0\le t\le t^\ast.
\end{equation*}
Integrating this inequality from $0$ to $t$
for $0\le t\le t^\ast$, we obtain
\begin{equation*}
    B(t)-B(0)
    \le
    %c_1c_0h^\nu
    %\int_0^t e^{-2c_1s}\,ds\\
    %&=
    %C_1C_0h^\nu
    %\frac{1-e^{-2C_1t}}{2C_1}\\
    %&=
    \frac{c_0}{2}
    \left(1-e^{-2c_1t}\right)h^\nu.
\end{equation*}

Consequently,
\begin{equation*}
    A(t)
    \le
    e^{2c_1t}A(0)
    +
    \frac{c_0}{2}
    \left(e^{2c_1t}-1\right)h^\nu
    \le
    %e^{2c_1t}c_2h^\nu+
    %\frac{c_0}{2}
    %\left(e^{2c_1t}-1\right)h^\nu\\
    %&\le
    %\left[
     %   c_2e^{2c_1T}
      %  +
       % \frac{c_0}{2}
        %\left(e^{2c_1T}-1\right)
    %\right]h^\nu=
    \tilde{c}h^\nu,
    \qquad 0\le t\le t^\ast.
\end{equation*}
In other words, we have
\[
    A(t)\le\tilde{c}h^\nu,
    \qquad 0\le t\le t^\ast.
\]
In particular,
\[
    A(t^\ast)
    \le
    \tilde{c}h^\nu
    <
    Mh^\nu,
\]
which contradicts \eqref{eq:bootstrap-first-contact}.
This establishes \eqref{eq:bootstrap-intermediate}.

\medskip

\noindent \emph{Step 2.} By \eqref{eq:bootstrap-smallness} and \eqref{eq:bootstrap-intermediate}, we obtain
\[
    h^{-\alpha}A(t)^{r/2}
    \le A(t),
    \qquad 0\le t\le T.
\]
Substituting this inequality into
\eqref{eq:bootstrap-differential}, we obtain
\[
    A'(t)
    \le
    2c_1A(t)+c_0c_1h^\nu,
    \qquad 0\le t\le T.
\]

Proceeding as in Step 1, we obtain
\begin{align*}
    A(t)
    &\le
    e^{2c_1t}A(0)
    +
    \frac{c_0}{2}
    \left(e^{2c_1t}-1\right)h^\nu\\
    &\le
    \left[
        c_2e^{2c_1T}
        +
        \frac{c_0}{2}
        \left(e^{2c_1T}-1\right)
    \right]h^\nu\\
    &=
    \tilde{c}h^\nu,
    \qquad 0\le t\le T.
\end{align*}
This establishes \eqref{eq:bootstrap-conclusion}
and completes the proof.
\end{proof}

\subsection{Numerical investigations}

Lemma~\ref{thm:bootstrap} is a result concerning inequalities. We examine numerically how sharp this result is.

We set $\alpha=1$, $r=4$, $\nu=2$, $T=1$,
and $c_0=c_1=c_2=1$.
In this case, we have $\alpha_\ast=1/2$, and the condition
$\nu/2-\alpha_\ast=1/2>0$ is satisfied.
The constant \eqref{eq:bootstrap-constant}
in Lemma~\ref{thm:bootstrap} is given by
\[
    \tilde c
    =e^2+\frac12(e^2-1)
    =\frac{3e^2-1}{2}
    \approx 10.58358415,
\]
and the condition \eqref{eq:bootstrap-smallness}
reduces to
\[
    (\tilde c+1)h\le1,
    \qquad
    0<h\le\frac{1}{\tilde c+1}\approx 0.08633.
\]
In the numerical experiments, we start with
the mesh size $h_0=0.08$ and successively halve it
to obtain
\[
    h_j=0.08\cdot2^{-j},
    \qquad j=0,1,\ldots,7.
\]
All these mesh sizes satisfy the condition
\eqref{eq:bootstrap-smallness}.

We consider the initial value problem obtained
by replacing the differential inequality with
the corresponding equality:
\begin{equation}\label{eq:ode}
    A_h'(t)=h^2+A_h(t)+h^{-1}A_h(t)^2,
    \qquad
    A_h(0)=h^2,\quad 0\le t\le1.
\end{equation}
Since $A_h(t)>0$, it follows from \eqref{eq:ode}
that $A_h'(t)>0$.
Hence, the maximum value of $A_h$ over the time
interval $[0,1]$ is attained at $t=1$, that is,
\begin{equation*}\label{eq:maximum}
    M_h=\max_{0\le t\le1} A_h(t)=A_h(1).
\end{equation*}
We also define the experimental order of convergence
$p_h$ associated with two successive mesh sizes
$2h$ and $h$ by
\begin{equation*}\label{eq:eoc}
    p_h=\frac{\log(M_{2h}/M_h)}{\log 2}.
\end{equation*}

For $0<h<1/4$, the solution of this initial value
problem can be explicitly expressed, on its interval
of existence, as
\begin{equation*}\label{eq:exact-solution}
    A_h(t)=hm\coth(\psi-mt)-\frac{h}{2},
    \qquad
    m=\sqrt{\frac14-h},\qquad
    \psi=\operatorname{arccoth}\!
    \left(\frac{h+\frac12}{m}\right).
\end{equation*}
Here, $\coth$ denotes the hyperbolic cotangent function,
and $\operatorname{arccoth}$ denotes its inverse.
For the mesh sizes used in the numerical experiments,
Lemma~\ref{thm:bootstrap} guarantees that the
solution exists throughout the interval $[0,1]$.

\begin{table}[htbp]
\centering
\caption{Maximum value $M_h$ over the time interval
and experimental order of convergence $p_h$.}
\label{tab:eoc}
\small
\begin{tabular}{rrrr}
\toprule
$h$ & $M_h$ & $M_h/h^2$ & $p_h$ \\
\midrule
0.080000 & $3.4364\times10^{-2}$ & 5.3694 & ---\\
0.040000 & $7.7697\times10^{-3}$ & 4.8560 & 2.1450\\
0.020000 & $1.8545\times10^{-3}$ & 4.6363 & 2.0668\\
0.010000 & $4.5341\times10^{-4}$ & 4.5341 & 2.0322\\
0.005000 & $1.1212\times10^{-4}$ & 4.4848 & 2.0158\\
0.002500 & $2.7878\times10^{-5}$ & 4.4605 & 2.0078\\
0.001250 & $6.9508\times10^{-6}$ & 4.4485 & 2.0039\\
0.000625 & $1.7354\times10^{-6}$ & 4.4425 & 2.0019\\
\bottomrule
\end{tabular}
\end{table}

\begin{figure}[htbp]
\centering
\includegraphics[width=0.7\linewidth]{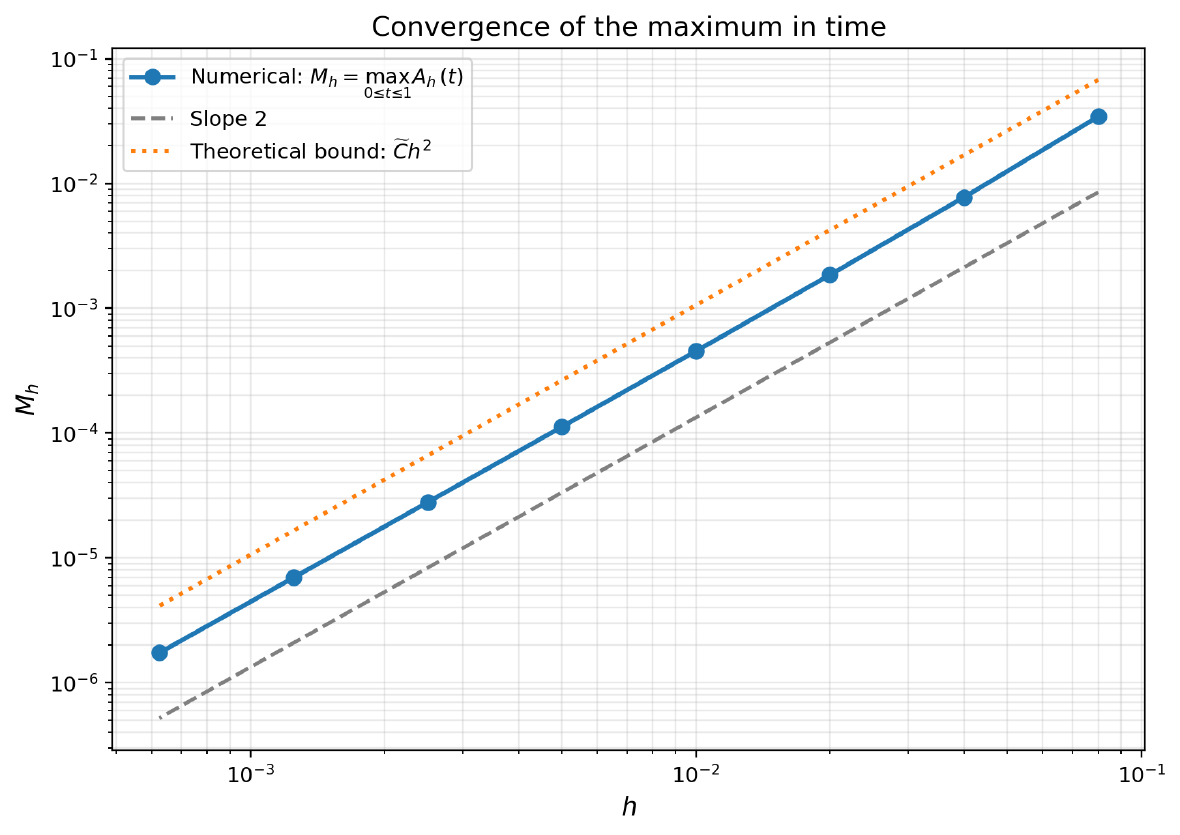}
\caption{Log--log plot of the maximum value
$M_h=\max_{0\le t\le1}A_h(t)$.
The solid line represents the computed values,
the dashed line is a reference line of slope $2$,
and the dotted line represents the theoretical
upper bound $\tilde c h^2$.}
\label{fig:loglog}
\end{figure}

As shown in Table~\ref{tab:eoc}, the experimental
order of convergence $p_h$ approaches $2$ as the
mesh size $h$ is successively halved.
Figure~\ref{fig:loglog} confirms the asymptotic
behavior $M_h\sim Ch^2$, with the computed values
closely following the reference line of slope $2$.
Furthermore, the computed values remain below
the theoretical upper bound $\tilde c h^2$.
These numerical results are consistent with the
conclusion of Lemma~\ref{thm:bootstrap}.

\section{DG method}
\label{sec:dg}

Throughout the remainder of this paper, we work on
the one-dimensional torus
\[
    \mathbb{T}=\mathbb{R}/\mathbb{Z},
\]
which is represented by the closed interval $[0,1]$
with its endpoints $0$ and $1$ identified; we write $I=(0,1)$ for its interior.
All functions are understood to be defined on
$\mathbb{T}$ with respect to the spatial variable,
and the Sobolev spaces are accordingly defined
on $\mathbb{T}$. 
The DG formulation and the associated notation
are also adapted to this periodic setting.
We therefore do not explicitly mention periodic
boundary conditions in what follows.

\subsection{Sobolev spaces}
For an open set $\Omega\subset\mathbb{R}$,
we denote the standard Sobolev space by
$W^{m,p}(\Omega)$, where $m$ is a nonnegative integer and $1\le p\le\infty$. 
The norm is defined by
\begin{equation*}
    \|v\|_{W^{m,p}(\Omega)}
    =
    \begin{cases}
    \displaystyle
    \left(
    \sum_{\ell=0}^m
    \|v^{(\ell)}\|_{L^p(\Omega)}^p
    \right)^{1/p},
    & 1\le p<\infty,\\[3mm]
    \displaystyle
    \max_{0\le \ell\le m}
    \|v^{(\ell)}\|_{L^\infty(\Omega)},
    & p=\infty.
    \end{cases}
\end{equation*}
Here, $v^{(\ell)}$ denotes the weak derivative of order
$\ell$, with the convention $v^{(0)}=v$.

The seminorm is defined by
\[
    |v|_{W^{m,p}(\Omega)}
    =
    \|v^{(m)}\|_{L^p(\Omega)}.
\]
In particular, we use the notation
$L^p(\Omega)=W^{0,p}(\Omega)$ and
$H^m(\Omega)=W^{m,2}(\Omega)$.

We denote by $W^{m,p}(\mathbb{T})$ the Sobolev
space of $1$-periodic functions belonging to
$W_{\mathrm{loc}}^{m,p}(\mathbb{R})$, equipped
with the norm
\[
    \|v\|_{W^{m,p}(\mathbb{T})}
    =
    \|v\|_{W^{m,p}(I)}.
\]
The corresponding seminorm is defined by
\[
    |v|_{W^{m,p}(\mathbb{T})}
    =
    |v|_{W^{m,p}(I)}.
\]
As usual, we write
\[
    L^p(\mathbb{T})=W^{0,p}(\mathbb{T}),
    \qquad
    H^m(\mathbb{T})=W^{m,2}(\mathbb{T}).
\]

\subsection{Mesh, DG function spaces and DG norms}
We represent the one-dimensional torus $\mathbb{T}$
by the fundamental interval $I=(0,1)$ and partition
it into subintervals
\[
    I_j=\left(x_{j-\frac12},x_{j+\frac12}\right),
    \qquad j=1,\ldots,N,
\]
where
\[
    0=x_{\frac12}<x_{\frac32}<\cdots
    <x_{N+\frac12}=1.
\]
The endpoints $x_{\frac12}$ and $x_{N+\frac12}$
represent the same cell interface on $\mathbb{T}$. Each subinterval \(I_j\) is called a \emph{cell}, and each point
\(x_{j+\frac12}\) is referred to as a \emph{cell interface}. 
The center of each cell is denoted by
\(x_j=\frac12(x_{j-\frac12}+x_{j+\frac12})\). 
Throughout, cell and interface indices are
interpreted periodically.

We introduce
\[
    \mathcal{T}_h=\{I_j\}_{j=1}^N
\]
and refer to it as a \emph{mesh}.
We define the cell lengths and the mesh size by
\[
    h_j=x_{j+\frac12}-x_{j-\frac12},
    \quad
    h=\max_{1\le j\le N}h_j,
\]
respectively.
We assume that the family of meshes
\(\{\mathcal{T}_h\}_{h>0}\) is \emph{quasi-uniform};
that is, there exists a constant \(\sigma>0\),
independent of \(h\), such that
\[
    h\le \sigma h_j,
    \quad j=1,\dots,N.
\]
Further, if $h=h_j$ for all $1\le j\le N$, we say that the family of meshes is \emph{uniform}.

For an integer \(k\ge 1\), \(\mathbb{P}^k(I_j)\)
denotes the space of restrictions to \(I_j\) of polynomials
of degree at most \(k\) with real coefficients, i.e.,
\[
    \mathbb{P}^k(I_j)
    =
    \Bigl\{
        p|_{I_j}
        \;\Bigm|\;
        p(x)=\sum_{\ell=0}^{k}a_\ell x^\ell,\ 
        a_\ell\in\mathbb{R}
    \Bigr\}.
\]

We define the DG finite element space by
\[
    V_h^k
    =
    \left\{
        v\in L^2(\mathbb{T})
        \;\middle|\;
        v|_{I_j}\in\mathbb{P}^k(I_j),
        \ j=1,\ldots,N
    \right\}.
\]
For a given mesh $\mathcal T_h$, a nonnegative
integer $m$, and $1\le p\le\infty$, we define
the broken Sobolev space by
\[
    W^{m,p}(\mathcal T_h)
    =
    \left\{
        v\in L^p(\mathbb{T})
        \;\middle|\;
        v|_{I_j}\in W^{m,p}(I_j),
        \quad j=1,\ldots,N
    \right\}
\]
and equip it with the norm
\begin{equation*}
    \|v\|_{W^{m,p}(\mathcal{T}_h)}
    =
    \begin{cases}
    \displaystyle
    \left(
    \sum_{j=1}^N
    \|v\|_{W^{m,p}(I_j)}^p
    \right)^{1/p},
    & 1\le p<\infty,\\[3mm]
    \displaystyle
    \max_{1\le j\le N}
    \|v\|_{W^{m,\infty}(I_j)},
    & p=\infty.
    \end{cases}
\end{equation*}
Similarly, the broken seminorm
$|v|_{W^{m,p}(\mathcal{T}_h)}$
is defined by replacing
$\|\cdot\|_{W^{m,p}(I_j)}$ and
$\|\cdot\|_{W^{m,\infty}(I_j)}$
in the above expression with
$|\cdot|_{W^{m,p}(I_j)}$ and
$|\cdot|_{W^{m,\infty}(I_j)}$, respectively.
We also write
$H^m(\mathcal{T}_h)=W^{m,2}(\mathcal{T}_h)$.
In particular, we have
\[
    L^2(\mathbb{T})=H^0(\mathcal{T}_h),
    \qquad
    L^\infty(\mathbb{T})=W^{0,\infty}(\mathcal{T}_h).
\]
Furthermore, for any nonnegative integer $m$,
we have the inclusion
\[
    V_h^k\subset H^m(\mathcal{T}_h).
\]

For simplicity, we use the following shorthand notation
for the inner products:
\begin{equation*}
    (v,w)_j
    =
    \int_{I_j}v(x)w(x)\,dx,
    \qquad
    (v,w)
    =
    \sum_{j=1}^N(v,w)_j.
\end{equation*}
We also use the following notation for the norms:
\begin{equation*}
    \|v\|_j
    =
    \|v\|_{L^2(I_j)},
    \qquad
    \|v\|
    =
    \|v\|_{L^2(\mathbb{T})},
    \qquad
    \|v\|_{\infty,j}
    =
    \|v\|_{L^\infty(I_j)},
    \qquad
    \|v\|_\infty
    =
    \|v\|_{L^\infty(\mathbb{T})}.
\end{equation*}

Let $v\in W^{1,1}(\mathcal{T}_h)$.
By the embedding $W^{1,1}(I_j)\subset C(\overline{I_j})$,
the one-sided limits of $v$ at each interior cell interface
\(x_{j+\frac12}\),
\[
    v^-_{j+\frac12}
    =
    \lim_{x\to x_{j+\frac12}-0}v(x),
    \qquad
    v^+_{j+\frac12}
    =
    \lim_{x\to x_{j+\frac12}+0}v(x),
\]
exist and are referred to as the left and right traces,
respectively.
In particular, since
$V_h^k\subset H^1(\mathcal{T}_h)
\subset W^{1,1}(\mathcal{T}_h)$,
the left and right traces are well defined for functions
in these spaces.

In accordance with the identification of the
endpoints of $I$, we adopt the convention
\[
    v^-_{\frac12}=v^-_{N+\frac12},
    \qquad
    v^+_{N+\frac12}=v^+_{\frac12}.
\]
This convention is used throughout the paper.

We define the jump and average for $j=0,1,\dots,N$ by
\[
    [v]_{j+\frac12}
    =
    v^+_{j+\frac12}-v^-_{j+\frac12},
    \qquad
    \{v\}_{j+\frac12}
    =
    \frac12
    \left(
        v^+_{j+\frac12}+v^-_{j+\frac12}
    \right).
\]
It follows that
$[v]_{\frac12}=[v]_{N+\frac12}$ and
$\{v\}_{\frac12}=\{v\}_{N+\frac12}$.
When the interface index is clear from the context,
we simply write \([v]\) and \(\{v\}\).

Furthermore, we define the boundary norms by
\[
    \|v\|_{\partial I_j}^2
    =
    \big(v^+_{j-\frac12}\big)^2
    +
    \big(v^-_{j+\frac12}\big)^2,
    \qquad
    \|v\|_{\Gamma_h}^2
    =
    \sum_{j=1}^N \|v\|_{\partial I_j}^2.
\]
For \(v,w\in W^{1,1}(\mathcal{T}_h)\),
it follows from the definition of the one-sided traces that
\[
    (vw)^\pm = v^\pm w^\pm.
\]
Moreover, we have the identity
\[
    [vw] = [v]\{w\} + \{v\}[w].
\]

Inverse inequalities play a fundamental role in error
analysis, as they allow us to control the derivatives
and boundary values of finite element functions in terms
of their $L^2$ norms. Throughout, $v_x$ denotes the cellwise derivative
of $v$ whenever $v$ belongs to a broken Sobolev space.

\begin{lemma}[Inverse inequalities]\label{lem:inverse}
    There exists a constant $C_{\mathrm{inv}}>0$,
    depending only on $k$ and independent of $h_j$, $h$,
    and $v$, such that, for any $v\in V_h^k$ and
    $j=1,\dots,N$,
    \begin{equation*}\label{eq:inverse_local}
        \|v_x\|_j
        \le C_{\mathrm{inv}}h_j^{-1}\|v\|_j,
        \quad
        \|v\|_{\partial I_j}
        \le C_{\mathrm{inv}}h_j^{-\frac12}\|v\|_j,
        \quad
        \|v\|_{\infty,j}
        \le C_{\mathrm{inv}}h_j^{-\frac12}\|v\|_j.
    \end{equation*}
    By the quasi-uniformity of the mesh, it follows that,
    for any $v\in V_h^k$,
    \begin{equation}\label{eq:inverse_global}
        \|v_x\|
        \le \tilde C_{\mathrm{inv}}h^{-1}\|v\|,
        \quad
        \|v\|_{\Gamma_h}
        \le \tilde C_{\mathrm{inv}}h^{-\frac12}\|v\|,
        \quad
        \|v\|_\infty
        \le \tilde C_{\mathrm{inv}}h^{-\frac12}\|v\|.
    \end{equation}
Here, we set $\tilde C_{\mathrm{inv}}=C_{\mathrm{inv}}\sigma$, which depends only on $k$ and $\sigma$. Note that $\sigma\ge1$, since
$h_j\le h\le\sigma h_j$, and hence $\sigma^{1/2}\le\sigma$.
\end{lemma}

%We introduce function spaces for time-dependent functions.
Let $T>0$ and let $X$ be a Banach space.
For $1\le p\le\infty$, we denote by $L^p(0,T;X)$
the space of all strongly measurable functions
$u:(0,T)\to X$ for which the norm
\begin{equation*}
    \|u\|_{L^p(0,T;X)}
    =
    \begin{cases}
    \displaystyle
    \left(
    \int_0^T\|u(t)\|_X^p\,dt
    \right)^{1/p},
    & 1\le p<\infty,\\[3mm]
    \displaystyle
    \operatorname*{ess\,sup}_{0<t<T}\|u(t)\|_X,
    & p=\infty
    \end{cases}
    \label{eq:Bochner_norm}
\end{equation*}
is finite, where functions that coincide almost
everywhere are identified.

When $X$ is a space of functions defined on $\mathbb{T}$,
we identify $u(t)$ with $u(t,\cdot)$.
In particular, for $X=H^{k+1}(\mathbb{T})$, we have
\[
    \|u\|_{L^\infty(0,T;H^{k+1}(\mathbb{T}))}
    =
    \operatorname*{ess\,sup}_{0<t<T}
    \|u(t,\cdot)\|_{H^{k+1}(\mathbb{T})}.
\]
Similarly, for $X=H^{k+1}(\mathcal{T}_h)$, we have
\[
    \|u\|_{L^\infty(0,T;H^{k+1}(\mathcal{T}_h))}
    =
    \operatorname*{ess\,sup}_{0<t<T}
    \|u(t,\cdot)\|_{H^{k+1}(\mathcal{T}_h)}
    =
    \operatorname*{ess\,sup}_{0<t<T}
    \left(
    \sum_{j=1}^N
    \|u(t,\cdot)\|_{H^{k+1}(I_j)}^2
    \right)^{1/2}.
\]

\subsection{The bilinear form \texorpdfstring{$D$}{D}}
For $v,w\in H^1(\mathcal{T}_h)$, we define the local
bilinear form $D_j$ on each cell by
\begin{equation*}
    D_j(v,w)
    =
    (v,w_x)_j
    -
    \left(\widehat v\,w^-\right)_{j+\frac12}
    +
    \left(\widehat v\,w^+\right)_{j-\frac12}.
\end{equation*}
Here,
$\widehat v_{j+\frac12}
=\widehat v\bigl(v^-_{j+\frac12},v^+_{j+\frac12}\bigr)$
is a numerical flux, which is assumed to be linear in
$v^-_{j+\frac12}$ and $v^+_{j+\frac12}$
, except for the nonlinear terms: in $D(f(u_h),w)$, the flux $\widehat{f}_h=\widehat f(u_h^-,u_h^+)$ (e.g.\ the Godunov flux or the conservative flux) is used in place of $\widehat{v}$, and it is not linear.
We use the shorthand notation
$\left(\widehat v\,w^\pm\right)_{j+\frac12}
=\widehat v_{j+\frac12}\,w^\pm_{j+\frac12}$.
In accordance with the periodic convention, $\widehat v_{\frac12}=\widehat v_{N+\frac12}$.

Furthermore, we define the global bilinear form $D$ by
\[
    D(v,w)
    =
    \sum_{j=1}^{N}D_j(v,w).
\]
When the numerical flux is chosen as
$\widehat v_{j+\frac12}=v^\pm_{j+\frac12}$,
we denote the corresponding bilinear forms by
$D_j^\pm(v,w)$ and $D^\pm(v,w)$, respectively.
Similarly, when the numerical flux is chosen as
$\widehat v_{j+\frac12}=\{v\}_{j+\frac12}$,
we denote the corresponding bilinear forms by
$D_j^c(v,w)$ and $D^c(v,w)$, respectively.

Summing the local contributions over all cells
and using the periodic convention for the
interface indices, we obtain

\begin{equation*}
    D(v,w)
    =
    (v,w_x)
    +
    \sum_{j=1}^N
    (\widehat v[w])_{j+\frac12}.
    \label{eq:D_global_periodic}
\end{equation*}

The bilinear forms $D^\pm$ and $D^c$ possess the following
properties, which play a fundamental role in error analysis
(see, e.g., \cite[Lemma~2.1]{zhang2021}).

\begin{lemma}
\label{lem:D-properties}
The following identities hold for any $v,w\in H^1(\mathcal{T}_h)$:
\begin{align}
    D^c(v,v)
    &=0,
    \label{eq:D-central-energy}\\
    D^+(v,v)
    &=\frac12\sum_{j=1}^N[v]_{j+\frac12}^2,
    \label{eq:D-plus-energy}\\
    D^-(v,w)+D^+(w,v)
    &=0,
    \label{eq:D-antisymmetry}\\
    D^c(v,w)+D^c(w,v)
    &=0,
    \label{eq:D-central-antisymmetry}\\
    D^-(v,w)+D^-(w,v)
    &=-\sum_{j=1}^N
    [v]_{j+\frac12}[w]_{j+\frac12},
    \label{eq:D-minus-symmetry}\\
    D^+(v,w)-D^-(v,w)
    &=\sum_{j=1}^N
    [v]_{j+\frac12}[w]_{j+\frac12}.
    \notag
\end{align}
Moreover, for $D\in\{D^+,D^-,D^c\}$, we have
\begin{equation*}
    D(v,1)=D(1,v)=0,
    \qquad \forall v\in H^1(\mathcal{T}_h),
    \label{eq:D-constant}
\end{equation*}
and, if $v\in H^1(\mathbb{T})$, then
\begin{equation*}
    D(v,w)=-(v_x,w),
    \qquad \forall w\in H^1(\mathcal{T}_h).
    \label{eq:D-consistency}
\end{equation*}
\end{lemma}

For $w\in H^1(\mathcal T_h)$, we define the jump seminorm by
\begin{equation*}
    |w|_{\mathrm J}
    =\Bigg(\sum_{j=1}^N [w]_{j+\frac12}^2\Bigg)^{1/2}.
\end{equation*}

The following estimate is the counterpart of \cite[Lemma~2.3]{tao2025local}.
It follows easily from the Cauchy--Schwarz inequality and the inverse
inequalities \eqref{eq:inverse_global}.

\begin{lemma}\label{lem:D_bound}
Let $D\in\{D^+,D^-,D^c\}$. Then, for any $v,w\in H^1(\mathcal T_h)$,
\begin{equation*}\label{eq:D_bound}
    |D(v,w)|
    \le
    \big(\|v\|+h^{\frac12}\|v\|_{\Gamma_h}\big)
    \big(\|w_x\|+h^{-\frac12}|w|_{\mathrm J}\big).
\end{equation*}
Moreover, if $w\in V_h^k$, then
\begin{equation*}\label{eq:D_bound_inv}
    |D(v,w)|
    \le
    Ch^{-1}\big(\|v\|+h^{\frac12}\|v\|_{\Gamma_h}\big)\|w\|,
\end{equation*}
where $C>0$ depends only on $k$ and $\sigma$.
\end{lemma}

\subsection{The form \texorpdfstring{$B$}{B}}

For $u,v,w\in H^1(\mathcal{T}_h)$, we define
the local form $B_j$ on each cell by
\begin{equation}
    B_j(u,v;w)
    =
    \left(v^-u^-[v]\right)_{j+\frac12}
    w^-_{j+\frac12}
    +
    \left(v^+v^+[u]\right)_{j-\frac12}
    w^+_{j-\frac12}.
    \label{eq:B_local}
\end{equation}
Here, we use the shorthand notation
$\left(v^\pm u^\pm[v]\right)_{j+\frac12}
=v^\pm_{j+\frac12}u^\pm_{j+\frac12}[v]_{j+\frac12}$,
and similarly for other terms.
Furthermore, we define the global form $B$ by
\begin{equation*}
    B(u,v;w)
    =
    \sum_{j=1}^{N}B_j(u,v;w).
    \label{eq:B_global}
\end{equation*}
The form $B$ is linear in $w$ but nonlinear in
the pair $(u,v)$.

Suppose that the exact solutions $u$ and $v$ are
continuous on $\overline{I}$ and periodic, that is,
$u,v\in H^1(I)$ and
$u(0)=u(1)$, $v(0)=v(1)$.
Then, since
$[u]_{j+\frac12}=[v]_{j+\frac12}=0$
for all $j=0,\dots,N$, we have
\[
    B_j(u,v;w)=0,
    \quad j=1,\dots,N,
    \qquad
    B(u,v;w)=0,
    \qquad
    \forall w\in H^1(\mathcal{T}_h).
\]

\subsection{Various projection operators}

In this subsection, we introduce several projection operators onto $V_h^k$ that will be used in the error analysis.
Throughout this subsection, we assume that
$v\in H^{k+1}(\mathcal{T}_h)$,
i.e., $v\in L^2(\mathbb{T})$ and
$v|_{I_j}\in H^{k+1}(I_j)$ on each cell.

\subsubsection*{\texorpdfstring{$L^2$}{L2} projection}

The $L^2$ projection $P_hv\in V_h^k$ of $v$ is defined by
\begin{equation}
    (P_hv,w)_j=(v,w)_j,
    \qquad
    \forall w\in \mathbb{P}^k(I_j),
    \quad j=1,\ldots,N.
    \label{eq:L2_projection}
\end{equation}
The projection $P_hv$ is uniquely determined and satisfies
$\|P_hv\|\le\|v\|$.

\subsubsection*{Generalized Gauss--Radau projection}

Let $0\le\theta\le1$ be fixed, and define the numerical
flux at each cell interface by
\begin{equation}
    \widehat{v}_{j+\frac12}
    =
    \theta v^-_{j+\frac12}
    +(1-\theta)v^+_{j+\frac12}
    \quad\text{for } v\in H^1(\mathcal{T}_h) .
    \label{eq:projection_flux}
\end{equation}

The generalized Gauss--Radau projection
$Q_h^\theta v\in V_h^k$ of $v$ is defined by the
following conditions:
\begin{subequations}\label{eq:generalized_GR_projection}
\begin{align}
    (Q_h^\theta v,w)_j
    &=
    (v,w)_j,
    \qquad
    \forall w\in \mathbb{P}^{k-1}(I_j),
    \quad j=1,\ldots,N,
    \label{eq:generalized_GR_projection_a}\\
    \widehat{Q_h^\theta v}_{j+\frac12}
    &=
    \widehat{v}_{j+\frac12},
    \qquad j=1,\ldots,N.
    \label{eq:generalized_GR_projection_b}
\end{align}
\end{subequations}
Here, $\widehat{Q_h^\theta v}_{j+\frac12}$ is obtained
by applying \eqref{eq:projection_flux} to the left
and right traces of $Q_h^\theta v$.
For $j=N$, the right traces are interpreted according
to the periodic boundary conditions as
$(Q_h^\theta v)^+_{N+\frac12}
=(Q_h^\theta v)^+_{\frac12}$ and
$v^+_{N+\frac12}=v^+_{\frac12}$.

The well-definedness of $Q_h^\theta$ has been established
in \cite[Lemma 4.1]{liu2015local}.

\begin{lemma}[{\cite[Lemma 4.1]{liu2015local}}]
\label{thm:Qtheta_well_defined}
Assume that either $\theta\neq\frac{1}{2}$,
or $\theta=\frac{1}{2}$ with $k$ even and $N$ odd.
Then, for any $v\in H^{k+1}(\mathcal{T}_h)$,
there exists a unique $Q_h^\theta v\in V_h^k$
satisfying \eqref{eq:generalized_GR_projection}.
\end{lemma}

\subsubsection*{Gauss--Radau projections}

When $\theta=1$, the numerical flux \eqref{eq:projection_flux} reduces to $\widehat v=v^-$.
Under the periodic boundary conditions,
\eqref{eq:generalized_GR_projection_b} is equivalent
to the condition at the right endpoint of each cell $I_j$,
\[
    (Q_h^1v)^-_{j+\frac12}=v^-_{j+\frac12},
    \qquad j=1,\ldots,N.
\]
We call this projection the left Gauss--Radau projection
and denote it by $P_h^-v=Q_h^1v$.
More precisely, $P_h^-v\in V_h^k$ is characterized by
\begin{subequations}\label{eq:GR_minus}
\begin{align}
    (P_h^-v,w)_j
    &=
    (v,w)_j,
    \qquad \forall w\in \mathbb{P}^{k-1}(I_j),
    \label{eq:GR_minus_a}\\
    (P_h^-v)^-_{j+\frac12}
    &=
    v^-_{j+\frac12},
    \qquad j=1,\ldots,N.
    \label{eq:GR_minus_b}
\end{align}
\end{subequations}

Similarly, when $\theta=0$, the numerical flux
\eqref{eq:projection_flux} reduces to $\widehat v=v^+$.
Under the periodic boundary conditions,
\eqref{eq:generalized_GR_projection_b} is equivalent
to the condition at the left endpoint of each cell $I_j$,
\[
    (Q_h^0v)^+_{j-\frac12}=v^+_{j-\frac12},
    \qquad j=1,\ldots,N.
\]
We call this projection the right Gauss--Radau projection
and denote it by $P_h^+v=Q_h^0v$.
More precisely, $P_h^+v\in V_h^k$ is characterized by
\begin{align*}
    (P_h^+v,w)_j
    &=
    (v,w)_j,
    \qquad \forall w\in \mathbb{P}^{k-1}(I_j),\\
    (P_h^+v)^+_{j-\frac12}
    &=
    v^+_{j-\frac12},
    \qquad j=1,\ldots,N.
\end{align*}

\subsubsection*{Orthogonality}
Let $\pi_h$ denote any of the projections
$P_h$, $P_h^-$, $P_h^+$, and $Q_h^\theta$,
and define the projection error by
\begin{equation*}
    \eta_v=\pi_hv-v.
    \label{eq:projection_error_def}
\end{equation*}

It follows from the definitions of the projections that the
corresponding projection errors satisfy the following orthogonality
properties.
These properties are used to eliminate certain terms involving
the projection errors from the error equations.
For $0\le\theta\le1$, we denote by $D_j^{\theta}(v,w)$
and $D^{\theta}(v,w)$ the forms $D_j(v,w)$ and $D(v,w)$,
respectively, with the numerical flux defined by
\eqref{eq:projection_flux}.
In particular, we have
$D^1=D^-$, $D^0=D^+$, and $D^{\frac12}=D^c$.

\begin{lemma}[Orthogonality properties of the projection errors]
\label{lem:projection_orthogonality}
The following assertions 
hold for any $v\in H^{k+1}(\mathcal{T}_h)$.
\begin{enumerate}
    \item[\textup{(i)}] If $\eta_v=P_hv-v$, then
    \begin{equation*}
        (\eta_v,z)=0,
        \qquad
        \forall z\in V_h^k.
        \label{eq:L2_orthogonality}
    \end{equation*}

    \item[\textup{(ii)}] If $\eta_v=P_h^-v-v$, then
    \begin{equation*}
        (\eta_v,z)_j=0,
        \quad
        \forall z\in\mathbb{P}^{k-1}(I_j),
        \qquad
        (\eta_v)^-_{j+\frac12}=0,
        \qquad
        j=1,\ldots,N,
        \label{eq:GR_minus_orthogonality}
    \end{equation*}
    and consequently,
    \begin{equation*}
        D^-(\eta_v,z)=0,
        \qquad
        \forall z\in V_h^k.
        \label{eq:D_minus_orthogonality}
    \end{equation*}

    \item[\textup{(iii)}] If $\eta_v=P_h^+v-v$, then
    \begin{equation*}
        (\eta_v,z)_j=0,
        \quad
        \forall z\in\mathbb{P}^{k-1}(I_j),
        \qquad
        (\eta_v)^+_{j-\frac12}=0,
        \qquad
        j=1,\ldots,N,
        \label{eq:GR_plus_orthogonality}
    \end{equation*}
    and consequently,
    \begin{equation*}
        D^+(\eta_v,z)=0,
        \qquad
        \forall z\in V_h^k.
        \label{eq:D_plus_orthogonality}
    \end{equation*}

    \item[\textup{(iv)}] Under the assumptions of
    Lemma~\ref{thm:Qtheta_well_defined},
    if $\eta_v=Q_h^\theta v-v$, then
    \begin{equation*}
        (\eta_v,z)_j=0,
        \quad
        \forall z\in\mathbb{P}^{k-1}(I_j),
        \qquad
        \widehat{\eta_v}_{j+\frac12}=0,
        \qquad
        j=1,\ldots,N,
        \label{eq:GGR_orthogonality}
    \end{equation*}
    and consequently,
    \begin{equation*}
        D^\theta(\eta_v,z)=0,
        \qquad
        \forall z\in V_h^k.
        \label{eq:D_theta_orthogonality}
    \end{equation*}
\end{enumerate}
\end{lemma}

\subsubsection*{Projection error estimates}

We summarize the properties and estimates of the errors associated with the projections defined above. 

The following local and global error estimates are well known
(see, e.g., \cite{ciarlet2002finite}).

\begin{lemma}[Local projection error estimates]
\label{lem:projection_error_local}
Let $\pi_h\in\{P_h,P_h^-,P_h^+\}$.
There exists a positive constant $C$ depending only on $k$
and independent of $h_j$, $h$, $j$, and $v$ such that
\begin{equation*}
    \|\eta_v\|_j
    +h_j^{\frac12}\|\eta_v\|_{\infty,j}
    +h_j^{\frac12}\|\eta_v\|_{\partial I_j}
    \le
    Ch_j^{k+1}|v|_{H^{k+1}(I_j)}
    \label{eq:projection_error_local}
\end{equation*}
for all $v\in H^{k+1}(\mathcal{T}_h)$ and $j=1,\ldots,N$.
\end{lemma}

\begin{lemma}[Global projection error estimates]
\label{lem:projection_error_global}
Let $\pi_h\in\{P_h,P_h^-,P_h^+\}$.
There exists a positive constant $C$ depending only on $k$
and independent of $h$ and $v$ such that
\begin{equation*}
    \|\eta_v\|
    +h^{\frac12}\|\eta_v\|_{\infty}
    +h^{\frac12}\|\eta_v\|_{\Gamma_h}
    \le
    Ch^{k+1}|v|_{H^{k+1}(\mathcal{T}_h)}
    \label{eq:projection_error_global}
\end{equation*}
for all $v\in H^{k+1}(\mathcal{T}_h)$.
\end{lemma}

For the generalized Gauss--Radau projection $Q_h^\theta$ ($0<\theta<1$), the following result is known.

\begin{lemma}%[{\cite[Lemma 4.2]{liu2015local}}]
\label{thm:Qtheta_error_estimate}
Let $\theta\ne 1/2$. Then, there exists a constant $C>0$,
depending only on $k$, $\theta$ and $\sigma$, such that,
for any $v\in H^{k+1}(\mathcal{T}_h)$,
\begin{equation}
\label{eq:Qtheta_error_estimate}
    \|\eta_v\|
    \le
    Ch^{k+1}|v|_{H^{k+1}(\mathcal{T}_h)}
\end{equation}
holds, where $\eta_v=Q_h^\theta v-v$. 
\end{lemma}

This lemma is directly taken from \cite[Lemma 4.2]{liu2015local}, where only the uniform mesh is considered. 
For the quasi-uniform mesh, the estimate \eqref{eq:Qtheta_error_estimate} follows by the same
argument as in \cite[Lemma 4.2]{liu2015local},
with appropriate scaling for quasi-uniform meshes. 
Specifically, by mapping each cell onto the reference interval via $x=x_j+(h_j/2)\xi$ where $-1\le\xi\le 1$, 
we obtain the same system of linear equations as in
\cite{liu2015local}. Consequently, we obtain, by a scaling argument, \eqref{eq:Qtheta_error_estimate} with  
the constant $C$ depending only on $k$, $\theta$,
and $\sigma$.

However, it is not explicitly stated in \cite[Lemma 4.2]{liu2015local}
whether the error estimate \eqref{eq:Qtheta_error_estimate}
also holds for $\theta=1/2$.
Our examination of their proof suggests that
their argument does not work in the case $\theta=1/2$.
We discuss this issue in Appendix ~\ref{ap:l34}. 

Since the generalized Gauss--Radau projection involves a global coupling through the traces
on adjacent cells, a local estimate of the form given in
Lemma~\ref{lem:projection_error_local} is not directly available.
Nevertheless, applying the inverse inequality
\eqref{eq:inverse_global} to $Q_h^\theta v-P_hv\in V_h^k$
and combining 
Lemmas~\ref{lem:projection_error_global} and \ref{thm:Qtheta_error_estimate}, 
we obtain the following estimate.

\begin{lemma}[Error estimate for the generalized Gauss--Radau projection, the case $\theta\ne 1/2$]
\label{lem:Qtheta_error_global}
Let $\theta\ne 1/2$. 
%Under the assumptions of Lemma~\ref{thm:Qtheta_well_defined},
Then, there exists a positive constant $C$ depending only on
$k$, $\theta$, and $\sigma$ and independent of $h$ such that, for any $v\in H^{k+1}(\mathcal{T}_h)$,
the projection error $\eta_v=Q_h^\theta v-v$ satisfies
\begin{equation*}
    \|\eta_v\|
    +h^{\frac12}\|\eta_v\|_{\infty}
    +h^{\frac12}\|\eta_v\|_{\Gamma_h}
    \le
    Ch^{k+1}|v|_{H^{k+1}(\mathcal{T}_h)}.
    \label{eq:Qtheta_error_global}
\end{equation*}
\end{lemma}

Unfortunately, we have not been able to establish
the error estimate for $\theta=1/2$ under the same
assumptions as in Lemma \ref{lem:Qtheta_error_global} (and \cite[Lemma 4.2]{liu2015local}).
Instead, by imposing a global regularity assumption
on the function to be projected, we have succeeded
in deriving an optimal-order error estimate.
This result is stated in the following lemma,
which is sufficient for the subsequent error analysis
of the LDG methods. The proof is postponed to Appendix~\ref{ap:central}. 

\begin{lemma}[Error estimate for the generalized Gauss--Radau projection, the case $\theta= 1/2$]
\label{lem:central_projection_error}
Assume that the mesh is uniform, $k$ is even,
and $N$ is odd.
Then there exists a constant $C_{\textup{ggr}}>0$, depending only
on $k$, such that the following estimates for $\eta_v=Q_h^{1/2}v-v$ hold:
\begin{align}
    \|\eta_v\|
    +h^{1/2}\|\eta_v\|_{\Gamma_h}
    &\le
    C_{\textup{ggr}}h^{k+1}|v|_{H^{k+2}(\mathbb{T})},
    \label{eq:central_projection_L2_error}\\
    \|\eta_v\|_\infty
    &\le
    C_{\textup{ggr}}h^{k+1}|v|_{W^{k+2,\infty}(\mathbb{T})},
    \label{eq:central_projection_Linfty_error}
\end{align}
for any $v\in H^{k+2}(\mathbb{T})$ and
$v\in W^{k+2,\infty}(\mathbb{T})$, respectively.
\end{lemma}

%
%\newpage
\section{Burgers--Poisson equation}
\label{sec:bp}

The Burgers--Poisson equation was introduced by Whitham \cite{1970023484846120098}
as a simplified model for shallow-water waves.
It combines nonlinear advection inherited from the
inviscid Burgers equation with nonlocal dispersive
effects arising from the coupling with a Poisson-type
equation. It is given by
\begin{align}
    u_t+\left(\frac{u^2}{2}-\phi\right)_x &= 0,
    \label{eq:BP1}\\
    \phi_{xx}-\phi &= u.
    \label{eq:BP2}
\end{align}

Here, $u=u(t,x)$ is the unknown function describing
the time evolution of the wave, while $\phi=\phi(t,x)$
is the potential function determined by $u$ through
the Poisson-type equation, where
$(t,x)\in [0,\infty)\times\mathbb{T}$.
Introducing an auxiliary variable $p=\phi_x$,
we rewrite the system \eqref{eq:BP1}--\eqref{eq:BP2}
as the following first-order system:

\begin{alignat}{2}
    u_t+\left(\frac{u^2}{2}\right)_x-p &= 0&\quad &\mbox{in }(0,T) \times \mathbb{T},\label{eq:BP5}\\
    p-\phi_x &= 0&&\mbox{in }(0,T)\times \mathbb{T},\label{eq:BP6}\\
    p_x-\phi-u &= 0&&\mbox{in }(0,T)\times \mathbb{T},\label{eq:BP7}
\end{alignat}
and pose the initial condition
\begin{equation}
    \label{eq:BP8}
    u(0,\cdot)=u_0\quad \mbox{on }\mathbb{T}.
\end{equation}
%We assume that, at least, $u_0\in H^2(\mathbb{T})$. 

The semi-discrete LDG scheme studied in \cite{liu2015local} is formulated as follows:
for any $0\le t\le T$, find 
\[
u_h=u_h(t)\in V_h^k,\quad p_h=p_h(t)\in V_h^k,\quad \phi_h=\phi_h(t)\in V_h^k
\]
such that
\begin{align}
    &((u_h)_t,\rho)
    -D\left(\frac{u_h^2}{2},\rho\right)
    -(p_h,\rho)
    =0,
    \label{eq:6a}\\
    &(p_h,\gamma)
    +D(\phi_h,\gamma)
    =0,
    \label{eq:6b}\\
    &-D(p_h,q)
    -(\phi_h+u_h,q)
    =0,
    \label{eq:6c}
\end{align}

for all test functions $\rho,\gamma,q\in V_h^k$,
together with the initial condition
\begin{equation}
    u_h(0)=P_hu_0,
    \label{eq:6g}
\end{equation}
where $P_h$ denotes the $L^2$ projection defined by \eqref{eq:L2_projection}. 

Here, for a fixed parameter $\theta\in[0,1/2]$,
the numerical fluxes
$\widehat{u_h^2},\widehat{\phi}_h,\widehat{p}_h$
are chosen as
\begin{align}
    \widehat{u_h^2}
    &=
    \frac{1}{3}
    \left(
        (u_h^+)^2
        +u_h^+u_h^-
        +(u_h^-)^2
    \right),
    \label{eq:6d}\\
    \widehat{\phi}_h
    &=
    \theta\phi_h^+
    +(1-\theta)\phi_h^-,
    \label{eq:6e}\\
    \widehat{p}_h
    &=
    (1-\theta)p_h^+
    +\theta p_h^-.
    \label{eq:6f}
\end{align}

Our error estimate for the LDG scheme above is summarized in the following theorem. 

\begin{theorem}
\label{thm:BP_error_estimate}
Let $k\ge 2$ be an even integer. 
Suppose that the Burgers--Poisson equation \eqref{eq:BP5}--\eqref{eq:BP7} with \eqref{eq:BP8} admits a unique smooth solution $(u,p,\phi)$ in $[0,T]\times\mathbb{T}$ and, in particular, assume that 
$
u, u_t\in L^\infty(0,T;H^{k+2}(\mathbb{T})).
$
Let the family of meshes  $\{\mathcal{T}_h\}_{h>0}$ be uniform, and assume that the number of cells $N$ is odd.
Suppose that $(u_h(t),p_h(t),\phi_h(t))\in V_h^k\times V_h^k\times V_h^k $ denotes the unique solution of the LDG scheme \eqref{eq:6a}--\eqref{eq:6g} for $0\le t\le T$ with the
numerical fluxes \eqref{eq:6d}--\eqref{eq:6f}. Then, there exist positive constants $M$ and $C_\star$ depending only on $k$, $\theta$, $T$, $C_{\textup{inv}}$, $C_{\textup{ggr}}$, $\|u\|_{L^\infty(0,T;H^{k+2}(\mathbb{T}))}$ and $\|u_t\|_{L^\infty(0,T;H^{k+2}(\mathbb{T}))}$ such that, if 
\begin{equation}
    \label{eq:optimal_error_estimate_0}
    (M+1)^{\frac12} h^{k-\frac12}\le 1,
\end{equation}
the following error estimate holds: 
\begin{equation}
\label{eq:optimal_error_estimate}
    \|u-u_h\|_{L^\infty(0,T;L^2(\mathbb{T}))}
    \le
    C_\star
    h^{k+1}.
\end{equation}
\end{theorem}

\begin{remark}
    In \cite[Theorem 4.5]{liu2015local}, the inequality \eqref{eq:optimal_error_estimate} is also proved with $C_\star$ depending on $\|u\|_{L^\infty(0,T;H^{k+1}(\mathbb{T}))}$ (and being  independent of $h$ and $t$). 
Compared with this, our estimate requires higher
regularity of the exact solution $u$.
This is because, as discussed in the preceding section,
we have concluded that Lemma~\ref{thm:Qtheta_error_estimate}
cannot be used in our error analysis and therefore
employ Lemma~\ref{lem:central_projection_error} instead.
\end{remark}

\begin{proof}[Proof of Theorem \ref{thm:BP_error_estimate}]
First, using the generalized Gauss--Radau projection $Q_h^{1/2}$,
we decompose the error as
\begin{equation*}
\label{eq:error_decomposition_u}
    e_u = u-u_h = \xi_u-\eta_u,
\end{equation*}
where
\[
    \xi_u=Q_h^{1/2}u-u_h,
    \qquad
    \eta_u=Q_h^{1/2}u-u.
\]
We also set $e_p=p-p_h$.
By consistency, the exact solution also satisfies the
semi-discrete LDG scheme \eqref{eq:6a}.
Subtracting the numerical scheme from the corresponding
equation for the exact solution, we obtain
\begin{equation*}
    ((e_u)_t,\rho)
    =
    D\left(
        \frac{u^2}{2}-\frac{u_h^2}{2},
        \rho
    \right)
    +(e_p,\rho).
    \label{eq:bp_error_eq_1}
\end{equation*}
Consequently, we have
\begin{equation}
    ((\xi_u)_t,\rho)
    =
    ((\eta_u)_t,\rho)
    +D\left(
        \frac{u^2}{2}-\frac{u_h^2}{2},
        \rho
    \right)
    +(e_p,\rho).
    \label{eq:bp_xi_error_eq_1}
\end{equation}
Taking $\rho=\xi_u$ in \eqref{eq:bp_xi_error_eq_1}, we obtain
\begin{align*}
    \frac{1}{2}\frac{d}{dt}\|\xi_u\|^2
    &=
    ((\eta_u)_t,\xi_u)
    +D\left(
        \frac{u^2}{2}-\frac{u_h^2}{2},
        \xi_u
    \right)
    +(e_p,\xi_u).
    \label{eq:bp_error_energy}
\end{align*}

By the definition of the form $D$, we have
\begin{align*}
    ((\xi_u)_t,\xi_u)
    &=
    ((\eta_u)_t,\xi_u)
    +\left(
        \frac{u^2}{2}-\frac{u_h^2}{2},
        (\xi_u)_x
    \right)
    +\sum_{j=1}^{N}
    \left(
        \frac{u^2}{2}
        -\frac{\widehat{u_h^2}}{2}
    \right)
    [\xi_u]_{j+\frac12}
    +(e_p,\xi_u).
\end{align*}

Adding and subtracting $\{u_h\}^2/2$ in the interface
terms on the right-hand side, we obtain
\begin{multline*}
    ((\xi_u)_t,\xi_u)
    =
    ((\eta_u)_t,\xi_u)
    +\left(
        \frac{u^2}{2}-\frac{u_h^2}{2},
        (\xi_u)_x
    \right)\\
        +\sum_{j=1}^{N}
    \left(
        \frac{u^2}{2}
        -\frac{\{u_h\}^2}{2}
    \right)
    [\xi_u]_{j+\frac12}
    +\sum_{j=1}^{N}
    \left(
        \frac{\{u_h\}^2}{2}
        -\frac{\widehat{u_h^2}}{2}
    \right)
    [\xi_u]_{j+\frac12}
    +(e_p,\xi_u).
\end{multline*}

Using the identity
$\frac{A^2}{2}-\frac{B^2}{2}
    =
    A(A-B)-\frac{(A-B)^2}{2}$ 
and the relations $\{u_h\}=\{Q_h^{1/2}u\}-\{\xi_u\}$ and $\{\eta_u\}=\{Q_h^{1/2}u\}-u$, 
we arrive at the following error equation:
\begin{equation}
    \frac12\frac{d}{dt}\|\xi_u\|^2
    =
    ((\eta_u)_t,\xi_u)
    +\sum_{i=1}^{5}\Theta_i
    +(e_p,\xi_u),
    \label{eq:xi-error-identity}
\end{equation}
where
\begin{align*}
    \Theta_1
    &=
    (u\xi_u,(\xi_u)_x)
    +\sum_{j=1}^{N}
    u\{\xi_u\}[\xi_u]_{j+\frac12},\\
    \Theta_2
    &=
    -(u\eta_u,(\xi_u)_x)
    -\sum_{j=1}^{N}
    u\{\eta_u\}[\xi_u]_{j+\frac12},\\
    \Theta_3
    &=
    -\frac12(\xi_u^2,(\xi_u)_x)
    -\frac12\sum_{j=1}^{N}
    \{\xi_u\}^2[\xi_u]_{j+\frac12},\\
    \Theta_4
    &=
    (\xi_u\eta_u,(\xi_u)_x)
    -\frac12(\eta_u^2,(\xi_u)_x)
    +\sum_{j=1}^{N}
    \{\xi_u\}\{\eta_u\}[\xi_u]_{j+\frac12}
    -\frac12\sum_{j=1}^{N}
    \{\eta_u\}^2[\xi_u]_{j+\frac12},\\
    \Theta_5
    &=
    \sum_{j=1}^{N}
    \left(
        \frac{\{u_h\}^2}{2}
        -\frac{\widehat{u_h^2}}{2}
    \right)
    [\xi_u]_{j+\frac12}.
\end{align*}

Following the proof of \cite[Theorem~4.5]{liu2015local},
we obtain the following estimates:

\begin{align*}
    |\Theta_1|
    &\le
    \frac12\|u_x\|_\infty\|\xi_u\|^2
    \le C\|\xi_u\|^2,\\
    |\Theta_2|
    &\le
    C\left(
        h^{2k+2}+\|\xi_u\|^2
    \right),\\
    |\Theta_3|
    &\le
    Ch^{-3/2}\|\xi_u\|^3,\\
    |\Theta_4|
    &\le
    Ch^{k-\frac12}\|\xi_u\|^2
    +Ch^{2k+\frac12}\|\xi_u\|
    \le
    C\left(
        h^{2k+2}+\|\xi_u\|^2
    \right),\\
    |\Theta_5|
    &\le
    C\left(
        h^{2k+2}
        +\|\xi_u\|^2
        +h^{-3/2}\|\xi_u\|^3
    \right).
\end{align*}

Moreover, it is straightforward to verify that
\begin{align*}
    |(e_p,\xi_u)|
    &\le
    C\left(h^{2k+2}+\|\xi_u\|^2\right).
\end{align*}

Consequently, it follows from \eqref{eq:xi-error-identity}
that
\begin{equation}
    \frac{d}{dt}\|\xi_u\|^2
    \le
    C_1\left(
        h^{2k+2}
        +\|\xi_u\|^2
        +h^{-3/2}\|\xi_u\|^3
    \right) .
    \label{eq:xi-differential-inequality}
\end{equation}
Moreover, since $u_h(0,\cdot)$ is defined by the $L^2$ projection, we derive
\begin{equation*}
    \|\xi_u(0,\cdot)\|^2 \le C_2h^{2k+2}.
\end{equation*}

Here, $C_1$ and $C_2$ are positive constants
independent of the mesh size $h$.
They depend only on $k$, $\theta$, $T$, $C_{\textup{inv}}$,
$C_{\textup{ggr}}$, $\|u\|_{L^\infty(0,T;H^{k+2}(\mathbb{T}))}$ and $\|u_t\|_{L^\infty(0,T;H^{k+2}(\mathbb{T}))}$.

Now we complete the proof of \eqref{eq:optimal_error_estimate} by applying Lemma~\ref{thm:bootstrap} in the following way.
Setting $A(t)=\|\xi_u(t)\|^2$, we can rewrite 
\eqref{eq:xi-differential-inequality}, together with
the initial estimate, as
\begin{equation*}
    A'(t)
    \le
    C_1\bigl(h^{2k+2}+A(t)+h^{-3/2}A(t)^{3/2}\bigr),
    \qquad
    A(0)\le C_2h^{2k+2}.
    \label{eq:A-differential-inequality}
\end{equation*}
This corresponds to the setting of Lemma \ref{thm:bootstrap} with
\begin{equation*}
    \nu=2k+2,\qquad
    \alpha=\tfrac32,\qquad
    r=3,
    \end{equation*}   
    and hence
    \begin{equation*}
    \alpha_\ast=\frac32,
    \qquad
    \frac{\nu}{2}-\alpha_\ast=k-\frac12>0.
    %\label{eq:bootstrap-parameters}
\end{equation*}
Therefore, we can apply Lemma~\ref{thm:bootstrap}.  
Indeed, if $h$ is small so that \eqref{eq:optimal_error_estimate_0} is satisfied, 
we deduce $A(t)\le Mh^{2k+2}$ for $0\le t\le T$, 
or equivalently,
\begin{equation*}
    \|\xi_u(t)\|\le M^{\frac12}h^{k+1},
    \qquad 0\le t\le T,
    \label{eq:xi-optimal-estimate}
\end{equation*}
where 
$M$ is defined as $M=\tilde{c}$ in \eqref{eq:bootstrap-constant}
with $c_0=1$, $c_1=C_1$ and $c_2=C_2$. 

On the other hand, by Lemma~\ref{lem:central_projection_error},
we know
\[
    \|\eta_u\|
    =
    \|Q_h^{1/2}u-u\|
    \le Ch^{k+1}.
\]

Combining these estimates, we finally obtain \eqref{eq:optimal_error_estimate}. This completes the proof. 
\end{proof}

\section{The Novikov equation}
\label{sec:nov}

The Novikov equation studied in \cite{tao2025local} is given by
\begin{align}
    m_t+4u^2u_x-3uu_xu_{xx}-u^2u_{xxx}&=0,
    \label{eq:novikov1}\\
    m-u+u_{xx}&=0.
    \label{eq:novikov2}
\end{align}
Here, $u=u(t,x)$ is the unknown function describing
the evolution of the wave, and $m=m(t,x)$ is the
momentum density defined by $m=u-u_{xx}$.

The Novikov equation is a nonlinear wave equation
derived by Novikov \cite{novikov2009generalizations} in the course of investigating
generalizations of the Camassa--Holm equation.

%
%In what follows, we impose periodic boundary conditions.
Introducing the auxiliary variables $p$ and $r$,
we rewrite the system
\eqref{eq:novikov1}--\eqref{eq:novikov2} as
\begin{alignat}{2}
    m_t+f(u)_x-p_x+(r^2u)_x+r(ru)_x&=0&\quad&\mbox{in }(0,T)\times \mathbb{T},
    \label{eq:novikov3}\\
    p-(u^2r)_x&=0&&\mbox{in }(0,T)\times \mathbb{T},
    \label{eq:novikov4}\\
    r-u_x&=0&&\mbox{in }(0,T)\times \mathbb{T},
    \label{eq:novikov5}\\
    m-u+r_x&=0&&\mbox{in }(0,T)\times \mathbb{T},
    \label{eq:novikov6}
\end{alignat}
where 
\[
f(u)=\frac{4}{3}u^3.
\]
The initial condition is prescribed for $u$ as
\begin{equation}
    u(0,\cdot)=u_0\quad \mbox{on }\mathbb{T}.
    \label{eq:novikov7}
\end{equation}
We then impose
\begin{equation}
    m(0,\cdot)=u_0-u_{0,xx}\quad \mbox{on }\mathbb{T}.
    \label{eq:novikov75}
\end{equation}

Using the form $B$ defined in \eqref{eq:B_local},
we formulate the semi-discrete LDG scheme as follows:
for $0\le t\le T$, find 
\[
u_h=u_h(t)\in V_h^k,
\quad m_h=m_h(t)\in V_h^k,
\quad p_h=p_h(t)\in V_h^k,\quad
r_h=r_h(t)\in V_h^k
\]
such that
\begin{align}
    &((m_h)_t,v)
    -D^-(f(u_h),v)
    +D^-(p_h,v)
    -D^+(r_h^2u_h,v)
    \notag\\
    &\qquad
    +(r_h(r_hu_h)_x,v)
    +B(u_h,r_h;v)
    =0,
    \label{eq:novikov8}\\
    &(p_h,q)
    +D^-(u_h^2r_h,q)
    =0,
    \label{eq:novikov9}\\
    &(r_h,\psi)
    +D^+(u_h,\psi)
    =0,
    \label{eq:novikov10}\\
    &(m_h,\varphi)
    -(u_h,\varphi)
    -D^-(r_h,\varphi)
    =0,
    \label{eq:novikov11}
\end{align}
for all test functions $v,q,\psi,\varphi\in V_h^k$,
together with the initial condition
\begin{equation}
    u_h(0)=P_h^+u_0.
    \label{eq:novikov12}
\end{equation}
Here, the numerical fluxes
$\widehat{f}_h,\widehat{p}_h,\widehat{r_h^2u_h},
\widehat{u_h^2r_h},\widehat{u}_h,\widehat{r}_h$
are chosen as
\begin{align}
    \widehat{f}_h
    &=
    f(u_h^-)
    =
    \frac{4}{3}(u_h^-)^3,
    \label{eq:flux_f_d}\\
    \widehat{p}_h
    &=
    p_h^-,
    \label{eq:flux_p}\\
    \widehat{r_h^2u_h}
    &=
    (r_h^+)^2u_h^+,
    \label{eq:flux_r2u}\\
    \widehat{u_h^2r_h}
    &=
    (u_h^-)^2r_h^-,
    \label{eq:flux_u2r}\\
    \widehat{u}_h
    &=
    u_h^+,
    \label{eq:flux_u}\\
    \widehat{r}_h
    &=
    r_h^-.
    \label{eq:flux_r}
\end{align}

As for the error of the LDG scheme above, we prove the following theorem, which corresponds to 
\cite[Theorem 4.1]{tao2025local}. 

\begin{theorem}
Assume that the Novikov equation \eqref{eq:novikov3}--\eqref{eq:novikov75} admits a unique smooth solution $(m,u,p,r)$ in $[0,T]\times \mathbb{T}$ and, in particular, that $u,u_t\in L^\infty(0,T;H^{k+3}(\mathbb{T}))$ for $k\ge 1$.
Let $(u_h(t),m_h(t),p_h(t),r_h(t))\in V_h^k\times V_h^k\times V_h^k\times V_h^k$ denote the solution of the LDG scheme
\eqref{eq:novikov8}--\eqref{eq:novikov12} for $0\le t\le T$ with the numerical fluxes \eqref{eq:flux_f_d}--\eqref{eq:flux_r}. Then, there exist positive constants $M$ and $C_\star$ independent of $h$
but depending on
$k, T, \|u\|_{L^\infty(0,T;H^{k+3}(\mathbb{T}))}$ and $\|u_t\|_{L^\infty(0,T;H^{k+3}(\mathbb{T}))}$ such that, if 
\begin{equation}
    (M+1)h^{2k-1}\le 1,
    \label{eq:novikov-hsmall}
\end{equation}
the following error estimate holds:
\begin{equation}
    \|u-u_h\|_{L^\infty(0,T;L^2(\mathbb{T}))}+\|r-r_h\|_{L^\infty(0,T;L^2(\mathbb{T}))}
    \le C_\star h^{k}.
    \label{eq:novikov13}
\end{equation}
\end{theorem}

\begin{proof}
Using the $L^2$ projection $P_h$ and the
Gauss--Radau projections $P_h^\pm$,
we decompose the errors as
\[
\begin{aligned}
    e_u&=u-u_h=\xi_u-\eta_u,\\
    e_p&=p-p_h=\xi_p-\eta_p,\\
    e_r&=r-r_h=\xi_r-\eta_r,\\
    e_m&=m-m_h=\xi_m-\eta_m,
\end{aligned}
\]
where
\[
\begin{aligned}
    \xi_u&=P_h^+u-u_h,
    &\eta_u&=P_h^+u-u,\\
    \xi_p&=P_h^-p-p_h,
    &\eta_p&=P_h^-p-p,\\
    \xi_r&=P_hr-r_h,
    &\eta_r&=P_hr-r,\\
    \xi_m&=P_hm-m_h,
    &\eta_m&=P_hm-m.
\end{aligned}
\]
We first briefly recall the derivation of a differential inequality. 
By consistency, the exact solution also satisfies
the variational equations
\eqref{eq:novikov8}--\eqref{eq:novikov11}.
Moreover, we have $B(u,r;v)=0$.
Subtracting the equations for the numerical solution
from those for the exact solution, we obtain
\begin{align*}
    ((e_m)_t,v)
    &=D^-(f(u)-f(u_h),v)
    -D^-(e_p,v)
    +D^+(r^2u-r_h^2u_h,v)
    \notag\\
    &\quad
    -(r(ru)_x-r_h(r_hu_h)_x,v)
    +B(u_h,r_h;v),\\
    (e_p,q)
    &=-D^-(u^2r-u_h^2r_h,q),\\
    (e_r,\psi)+D^+(e_u,\psi)
    &=0,\\
    (e_m,\varphi)-(e_u,\varphi)-D^-(e_r,\varphi)
    &=0.
\end{align*}

Substituting the error decompositions
$e_w=\xi_w-\eta_w$, $w\in\{u,p,r,m\}$,
into the above equations and using the orthogonality
properties of the projections stated in
Lemma~\ref{lem:projection_orthogonality}, we have
\[
\begin{gathered}
    (\eta_r,\psi)=0,\qquad
    (\eta_m,v)=0,\qquad
    ((\eta_m)_t,v)=0,\\
    D^-(\eta_p,v)=0,\qquad
    D^+(\eta_u,\psi)=0.
\end{gathered}
\]
Consequently, the error equations reduce to
\begin{align}
    ((\xi_m)_t,v)
    &=D^-(f(u)-f(u_h),v)
    -D^-(\xi_p,v)
    +D^+(r^2u-r_h^2u_h,v)
    \notag\\
    &\quad
    -(r(ru)_x-r_h(r_hu_h)_x,v)
    +B(u_h,r_h;v),
    \label{eq:novikov14}\\
    (\xi_p,q)
    &=(\eta_p,q)
    -D^-(u^2r-u_h^2r_h,q),
    \label{eq:novikov15}\\
    (\xi_r,\psi)
    &=-D^+(\xi_u,\psi),
    \label{eq:novikov16}\\
    (\xi_m,\varphi)-(\xi_u,\varphi)
    &=(\eta_m,\varphi)-(\eta_u,\varphi)
    \notag\\
    &\quad
    +D^-(\xi_r,\varphi)-D^-(\eta_r,\varphi).
    \label{eq:novikov17}
\end{align}

We now choose the test functions appropriately
as follows:
\begin{enumerate}
    \item
    Take $v=\xi_u$, $q=-\xi_r$, and $\psi=\xi_p$
    in \eqref{eq:novikov14}--\eqref{eq:novikov16},
    respectively.

    \item
    Take $\psi=(\xi_r)_t$ in \eqref{eq:novikov16}.

    \item
    Differentiate \eqref{eq:novikov17} with respect
    to time and take $\varphi=-\xi_u$.
\end{enumerate}
Combining the resulting identities, we obtain
\begin{equation*}
    \frac12\frac{d}{dt}
    \left(\|\xi_r\|^2+\|\xi_u\|^2\right)
    =
    ((\xi_m)_t,\xi_u)
    +((\eta_u)_t,\xi_u)
    +D^-((\eta_r)_t,\xi_u)
    =
    \sum_{i=1}^{5}\Theta_i,
\end{equation*}
where
\begin{align*}
    \Theta_1
    &=
    -(\eta_p,\xi_r)
    +((\eta_u)_t,\xi_u)
    +D^-((\eta_r)_t,\xi_u),\\
    \Theta_2
    &=
    D^-(f(u)-f(u_h),\xi_u),\\
    \Theta_3
    &=
    D^+(r^2u-r_h^2u_h,\xi_u)
    +D^-(u^2r-u_h^2r_h,\xi_r),\\
    \Theta_4
    &=
    -(r(ru)_x-r_h(r_hu_h)_x,\xi_u),\\
    \Theta_5
    &=
    B(u_h,r_h;\xi_u).
\end{align*}

By \cite[Lemma 4.3]{tao2025local}, we obtain
\begin{align*}
    \Theta_1
    &\leq C(\|\xi_u\|^2+\|\xi_r\|^2)+Ch^{2k+2},\\
    \Theta_2
    &\leq C(\|\xi_u\|^2+\|\xi_r\|^2)+Ch^{2k+2}.
\end{align*}
To estimate $\Theta_2$, however, it is necessary
to control the nonlinear term $f(u)-f(u_h)$.
Although this is a nontrivial task in general,
the authors of \cite{tao2025local} overcome this difficulty by exploiting
the energy stability of the scheme \cite[Theorem 3.1]{tao2025local}
and a discrete Sobolev inequality \cite[Lemma 2.2]{tao2025local}.

Next, following the argument in
\cite[Lemma 4.4]{tao2025local}, we obtain
\begin{align}
    \Theta_3
    \leq{}&
    Ch^{-1}(\|\xi_r\|^4+\|\xi_u\|^4)
    +C(\|\xi_r\|^2+\|\xi_u\|^2)
    +Ch^k\|\xi_u\|
    +Ch^k\|\xi_r\|
    \notag\\
    &+D^+(\xi_r^2\xi_u,\xi_u)
    +D^-(\xi_u^2\xi_r,\xi_r)
    -\frac{1}{2}\sum_{j=1}^{N}
    (u[\xi_r])_{j+\frac12}^2
    +\widetilde{\Gamma}_1,
    \label{eq:novikov_theta3}
\end{align}
where
\begin{multline*}
    \widetilde{\Gamma}_1
    =
    -\sum_{j=1}^{N}
    \Big[
        \big(u(\xi_r^+)^2+2r\xi_r^+\xi_u^+\big)
        [\xi_u]
        +\big(r(\xi_u^-)^2+2u\xi_r^-\xi_u^-\big)
        [\xi_r]
    \Big]_{j+\frac12}
    \\
    -\sum_{j=1}^{N}
    \Big[
        u(\xi_r^-)^2\xi_u^-
        -u(\xi_r^+)^2\xi_u^+
        +r(\xi_u^-)^2\xi_r^-
        -r(\xi_u^+)^2\xi_r^+
    \Big]_{j+\frac12}.
    \label{eq:novikov_gamma1}
\end{multline*}

Similarly, following the argument in
\cite[Lemma 4.5]{tao2025local}, we obtain
\begin{equation}
    \Theta_4
    \leq 
    Ch^{-1}(\|\xi_r\|^4+\|\xi_u\|^4)
    +C(\|\xi_r\|^2+\|\xi_u\|^2)
    +Ch^k\|\xi_u\|
    -(\xi_r(\xi_r\xi_u)_x,\xi_u)
    +\widetilde{\Gamma}_2,
    \label{eq:novikov_theta4}
\end{equation}
where
\begin{equation*}
    \widetilde{\Gamma}_2
    =
    \sum_{j=1}^{N}
    \Big[
        -ru\xi_r^-\xi_u^-
        +ru\xi_r^+\xi_u^+
        +r\xi_r^-(\xi_u^-)^2
        -r\xi_r^+(\xi_u^+)^2
        +\frac12u\xi_u^-(\xi_r^-)^2
        -\frac12u\xi_u^+(\xi_r^+)^2
    \Big]_{j+\frac12}.
    \label{eq:novikov_gamma2}
\end{equation*}

Furthermore, following the argument in
\cite[Lemma 4.6]{tao2025local}, we obtain
\begin{equation}
    \Theta_5
    \leq
    C(\|\xi_r\|^4+\|\xi_u\|^4)
    +C(\|\xi_r\|^2+\|\xi_u\|^2)
    +Ch^k\|\xi_u\|
    +Ch^k\|\xi_r\|
    -B(\xi_u,\xi_r;\xi_u)
    +\widetilde{\Gamma}_3,
    \label{eq:novikov_theta5}
\end{equation}
where
\begin{equation*}
    \widetilde{\Gamma}_3
    =
    \sum_{j=1}^{N}
    \Big[
        (-ru+r\xi_u^-+u\xi_r^-)
        \xi_u^-[\xi_r]
        +2r\xi_r^+\xi_u^+[\xi_u]
    \Big]_{j+\frac12}.
    \label{eq:novikov_gamma3}
\end{equation*}

Following the argument in
\cite[Lemma 4.7]{tao2025local},
we can estimate the interface terms as
\begin{equation*}
    \widetilde{\Gamma}_1
    +\widetilde{\Gamma}_2
    +\widetilde{\Gamma}_3
    -\frac12\sum_{j=1}^{N}
    (u[\xi_r])_{j+\frac12}^2
    \leq
    Ch^{-1}(\|\xi_u\|^4+\|\xi_r\|^4)
    +C\|\xi_r\|^2.
    \label{eq:novikov_gamma_estimate}
\end{equation*}

Moreover, the quartic terms extracted in \eqref{eq:novikov_theta3}, \eqref{eq:novikov_theta4} and \eqref{eq:novikov_theta5} cancel. Indeed, applying the nonlinear stability identity \cite[(3.4)]{tao2025local} to $(\xi_u,\xi_r)\in V_h^k\times V_h^k$ (see \cite[(4.20)]{tao2025local}) yields
\[
    D^+(\xi_r^2\xi_u,\xi_u)+D^-(\xi_u^2\xi_r,\xi_r)
    -(\xi_r(\xi_r\xi_u)_x,\xi_u)-B(\xi_u,\xi_r;\xi_u)=0.
\]

Combining the above estimates with this identity and applying Young's
inequality, we obtain the following
differential inequality, which is analogous to
that in \cite[Lemma 4.8]{tao2025local}:
\begin{align}
    \frac12\frac{d}{dt}
    (\|\xi_r\|^2+\|\xi_u\|^2)
    \leq{}&
    Ch^{-1}(\|\xi_r\|^4+\|\xi_u\|^4)
    +C(\|\xi_r\|^2+\|\xi_u\|^2)
    +Ch^{2k}.
    \label{eq:novikov_differential_inequality}
\end{align}

We now complete the proof in the following way. 
Set
\[
    A(t)=\|\xi_u(t)\|^2+\|\xi_r(t)\|^2.
\]

We rewrite the differential inequality
\eqref{eq:novikov_differential_inequality},
together with the initial estimate, as
\begin{equation*}
    A'(t)
    \le
    C_1\bigl(h^{2k}+A(t)+h^{-1}A(t)^2\bigr),
    \qquad
    A(0)\le C_2h^{2k},
    \label{eq:novikov_A_differential_inequality}
\end{equation*}
where $C_1$ and $C_2$ are independent of $h$
but depend on
$\|u\|_{L^\infty(0,T;H^{k+3}(\mathbb{T}))}$. 

This corresponds to the setting of
Lemma~\ref{thm:bootstrap} with
\[
    \nu=2k,\quad
    \alpha=1,\quad
    r=4.
    \]
(Here $r$ denotes the exponent in Lemma~\ref{thm:bootstrap}, not the auxiliary variable $r=u_x$.)
Hence, we have 
\[
\alpha_\ast=\frac{\alpha}{r-2}=\frac12,
    \quad
    \frac{\nu}{2}-\alpha_\ast=k-\frac12>0.
    \label{eq:novikov_bootstrap_parameters}
\]
At this stage, we define $M$ by $M=\tilde{c}$ in \eqref{eq:bootstrap-constant} with $c_0=1$, $c_1=C_1$ and $c_2=C_2$. Then, in view of Lemma~\ref{thm:bootstrap}, if \eqref{eq:novikov-hsmall} is satisfied, we deduce
%\[
%    A(t)\le  Mh^{2k},
%    \quad 0\le t\le T,
%\]
%or equivalently,
\begin{equation}
    \|\xi_u(t)\|^2+\|\xi_r(t)\|^2
    \le Mh^{2k},
    \quad 0\le t\le T.
    \label{eq:novikov_xi_estimate}
\end{equation}
%Finally, by the approximation properties of the
%projections and the inverse inequality, we have
%\[
% \|e_u(t)\|_{L^\infty(I)}
% + \|e_r(t)\|_{L^\infty(I)}
% \leq Ch^{k+1/2}
%      + Ch^{-1/2}A(t)^{1/2}.
%\]
%Since $\nu=2k>1$ for $k\geq1$,
%the a priori assumption imposed above 
%is justified by the discussion of Subsection \ref{sec:local}.

On the other hand, by the approximation properties
of the projections, we have
\[
    \|\eta_u\|+\|\eta_r\|
    \le Ch^{k+1}.
\]
Combining this estimate with
\eqref{eq:novikov_xi_estimate}, we finally obtain the desired \eqref{eq:novikov13}.
\end{proof}

\section{The Fornberg--Whitham--type equation}
\label{sec:fw}

The Fornberg--Whitham--type equation studied in
\cite{zhang2021} is given (formally) by
\begin{equation}
    u_t+f(u)_x+(1-\partial_x^2)^{-1}u_x=0.
    \label{eq:fw1}
\end{equation}

Here, $u=u(t,x)$ is the unknown function describing
the evolution of the wave, and the nonlinear flux
function is given by 
\[
f(u)=\frac{1}{p}u^p,\quad
p\ge 2 \ \mbox{an integer}.
\]

In particular, the case $p=2$ corresponds to the
Fornberg--Whitham equation.
The Fornberg--Whitham equation is a nonlinear wave
equation involving a nonlinear convection term
and a nonlocal dispersive term.
It can also be obtained by eliminating the auxiliary
variable $\phi$ from the Burgers--Poisson system
considered in section \ref{sec:bp}.
Thus, the Fornberg--Whitham--type equation considered
in this Section can be regarded as a generalization
of the Burgers--Poisson equation in terms of its
nonlinear convection term.

Introducing the auxiliary variables $v$ and $q$,
we understand \eqref{eq:fw1} as the following system:
\begin{alignat}{2}
    u_t+f(u)_x+v&=0&\quad&\mbox{in }(0,T)\times \mathbb{T},
    \label{eq:fw3}\\
    v-q_x-u_x&=0&&\mbox{in }(0,T)\times \mathbb{T},
    \label{eq:fw4}\\
    q-v_x&=0&&\mbox{in }(0,T)\times \mathbb{T}
    \label{eq:fw5}
\end{alignat}
with the initial condition
\begin{equation}
    u(0,x)=u_0(x)\quad \mbox{on }\mathbb{T}.
    \label{eq:fw2}
\end{equation}

The semi-discrete LDG scheme is formulated as follows:
for $0\le t\le T$, find  
\[
u_h=u_h(t)\in V_h^k,\quad
v_h=v_h(t)\in V_h^k,\quad
q_h=q_h(t)\in V_h^k
\]
such that
\begin{align*}
    ((u_h)_t,\phi)
    -D(f(u_h),\phi)
    +(v_h,\phi)
    &=0,\\
    (v_h,\varphi)
    +D(q_h,\varphi)
    +D(u_h,\varphi)
    &=0,\\
    (q_h,\psi)
    +D(v_h,\psi)
    &=0
\end{align*}
for all test functions $\phi,\varphi,\psi\in V_h^k$.

In \cite{zhang2021}, two equivalent formulations of
the Fornberg--Whitham--type equation are considered,
and dissipative LDG schemes (D1 and D2) and
conservative LDG schemes (C1 and C2) are proposed
for the respective formulations.
Since the same nonlinear differential inequalities
arise in the course of the error analysis for the
two formulations, we restrict our attention to
the dissipative LDG scheme (D1) and the
conservative LDG scheme (C1) below.

\paragraph{Dissipative LDG scheme (D1).}

For the nonlinear flux function $f(u)$, we adopt
the following Godunov flux:
\begin{equation}
    \widehat{f}_h
    =
    \begin{cases}
        \displaystyle
        \min_{u_h^-\le s\le u_h^+} f(s),
        &u_h^-<u_h^+,\\[2mm]
        \displaystyle
        \max_{u_h^+\le s\le u_h^-} f(s),
        &u_h^+\le u_h^-.
    \end{cases}
    \label{eq:fw_flux_f_d}
\end{equation}
The remaining numerical fluxes are chosen as
\begin{equation*}
    \widehat{u}_h=u_h^-,
    \qquad
    \widehat{v}_h=v_h^+,
    \qquad
    \widehat{q}_h=q_h^-.
    \label{eq:fw_flux_d}
\end{equation*}
Consequently, the dissipative LDG scheme can be
written as
\begin{align}
    ((u_h)_t,\phi)
    -D(f(u_h),\phi)
    +(v_h,\phi)
    &=0,
    \label{eq:fw_d1_1}\\
    (v_h,\varphi)
    +D^-(q_h,\varphi)
    +D^-(u_h,\varphi)
    &=0,
    \label{eq:fw_d1_2}\\
    (q_h,\psi)
    +D^+(v_h,\psi)
    &=0.
    \label{eq:fw_d1_3}
\end{align}
Here, the form $D$ appearing in \eqref{eq:fw_d1_1}
is defined using the Godunov flux
\eqref{eq:fw_flux_f_d}.

The initial condition is prescribed as
\begin{equation}
    u_h(0)=P_h^-u_0.
    \label{eq:fw_d1_initial}
\end{equation}

\paragraph{Conservative LDG scheme (C1).}

We introduce the primitive function
\[
    F(u)=\frac{1}{p(p+1)}u^{p+1},
\]
which satisfies $F'(u)=f(u)$.
The numerical flux associated with $f(u)$
is chosen as
\begin{equation}
    \widehat{f}_h
    =
    \begin{cases}
        \displaystyle
        \frac{[F(u_h)]}{[u_h]},
        &[u_h]\ne 0,\\[2mm]
        f(\{u_h\}),
        &[u_h]=0.
    \end{cases}
    \label{eq:fw_flux_f_c}
\end{equation}
In particular, for $f(u)=\frac1p u^p$,
this numerical flux can be explicitly expressed as
\begin{equation*}
    \widehat{f}_h
    =
    \frac{1}{p(p+1)}
    \sum_{\ell=0}^{p}
    (u_h^+)^{p-\ell}(u_h^-)^\ell.
    \label{eq:fw_flux_f_c_explicit}
\end{equation*}

For the remaining numerical fluxes, we adopt
the central fluxes
\begin{equation*}
    \widehat{u}_h=\{u_h\},
    \qquad
    \widehat{v}_h=\{v_h\},
    \qquad
    \widehat{q}_h=\{q_h\}.
    \label{eq:fw_flux_c}
\end{equation*}

The conservative LDG scheme can thus be written as
\begin{align}
    ((u_h)_t,\phi)
    -D(f(u_h),\phi)
    +(v_h,\phi)
    &=0,
    \label{eq:fw_c1_1}\\
    (v_h,\varphi)
    +D^c(q_h,\varphi)
    +D^c(u_h,\varphi)
    &=0,
    \label{eq:fw_c1_2}\\
    (q_h,\psi)
    +D^c(v_h,\psi)
    &=0.
    \label{eq:fw_c1_3}
\end{align}
Here, the form $D$ appearing in \eqref{eq:fw_c1_1}
is defined using the conservative numerical flux
\eqref{eq:fw_flux_f_c}.

The initial condition is prescribed as
\begin{equation}
    u_h(0)=P_hu_0,
    \label{eq:fw_c1_initial}
\end{equation}
where $P_h$ denotes the $L^2$ projection operator. 

We revisit the error estimates presented in \cite[Theorem 2.1]{zhang2021}. In doing so, set
\begin{equation*}
    \label{eq:F}
f_{\max}^{(2)}(L)=\max_{|s|\leq L}|f'(s)| + \max_{|s|\leq L}|f''(s)|,
\end{equation*}
where 
\begin{equation*}
\label{eq;fw-bound-u}
 L=1+\|u\|_{L^\infty(0,T;L^\infty(\mathbb{T}))}.
\end{equation*}
Furthermore, set 
\begin{equation*}
    \mu
    =
    \begin{cases}
        2,&\text{for (D1) with $p$ odd},\\
        1,&\text{for (D1) with $p$ even},\\
        0,&\text{for (C1)}.
    \end{cases}
    \label{eq:fw_mu}
\end{equation*}

\begin{theorem}
\label{thm:FW}
Assume that the Fornberg--Whitham--type equation \eqref{eq:fw3}--\eqref{eq:fw2} admits a unique smooth solution $(u,v,q)$ in $[0,T]\times\mathbb{T}$ and, in particular, that $u\in L^\infty(0,T;H^{k+2}(\mathbb{T}))$. Let $(u_h(t),v_h(t),q_h(t))\in V_h^k\times V_h^k\times V_h^k$ be the solution of the LDG schemes \textup{(D1)} or \textup{(C1)} for $0\le t\le T$. 
Then, there exist positive constants $h_0$, $M$ and $C_\star$ which are independent of $h$
but depend on $k$, $T$, $L$, $f^{(2)}_{\max}(L)$ and 
$\|u\|_{L^\infty(0,T;H^{k+2}(\mathbb{T}))}$ such that, if 
$0<h\le h_0$ and
\begin{equation}
\label{eq:fw-hsmall}
(M+1)^\frac12 h^{k+\frac{\mu}{2}-\frac{3}{2}}\le 1, 
\end{equation}
the following error estimates hold: 
\begin{equation}
    \|u-u_h\|_{L^\infty(0,T;L^2(\mathbb{T}))}
    \le
    \begin{cases}
        C_\star h^{k+1},
        &\text{for \textup{(D1)} with $p$ odd},\quad k\ge 1,\\
        C_\star 
        h^{k+\frac12},
        &\text{for \textup{(D1)} with $p$ even},\quad k\ge 2,\\
        C_\star h^k,
        &\text{for \textup{(C1)}},\quad k\ge 2.
    \end{cases}
    \label{eq:fw_final_error_estimate}
\end{equation}
\end{theorem}

\begin{remark}
 \label{rem:D1}
In \cite[Theorem 2.1]{zhang2021}, it is stated that the error estimate \eqref{eq:fw_final_error_estimate} is valid for \textup{(D1)} with even $p$ and $k\ge 1$. However, we believe that its proof is not sufficiently justified. We provide more specific remarks in Appendix \ref{app:D1}. 
\end{remark}

\subsection*{Derivation of a differential inequality for (D1)}
Using the Gauss--Radau projections $P_h^\pm$,
we decompose the errors as
\[
\begin{aligned}
    e_u&=u-u_h=\xi_u-\eta_u,\\
    e_v&=v-v_h=\xi_v-\eta_v,\\
    e_q&=q-q_h=\xi_q-\eta_q,
\end{aligned}
\]
where
\[
\begin{aligned}
    \xi_u&=P_h^-u-u_h,
    &\eta_u&=P_h^-u-u,\\
    \xi_v&=P_h^+v-v_h,
    &\eta_v&=P_h^+v-v,\\
    \xi_q&=P_h^-q-q_h,
    &\eta_q&=P_h^-q-q.
\end{aligned}
\]

We define the form $H$ associated with the nonlinear
term by
\begin{equation}
    H(f;u,u_h,\phi)
    =
    (f(u)-f(u_h),\phi_x)
    +\sum_{j=1}^{N}
    \big((f(u)-\widehat{f}_h)[\phi]\big)_{j+\frac12}.
    \label{eq:fw_H}
\end{equation}

By consistency, the exact solution also satisfies
the equations
\eqref{eq:fw_d1_1}--\eqref{eq:fw_d1_3}.
Subtracting the equations for the LDG solution
from those for the exact solution, we obtain
\begin{align*}
    ((e_u)_t,\phi)+(e_v,\phi)
    &=H(f;u,u_h,\phi),\\
    (e_v,\varphi)
    +D^-(e_q,\varphi)
    +D^-(e_u,\varphi)
    &=0,\\
    (e_q,\psi)+D^+(e_v,\psi)
    &=0.
\end{align*}

Substituting the error decompositions
$e_w=\xi_w-\eta_w$, $w\in\{u,v,q\}$,
into the above equations and using the orthogonality
properties of the projections, we have
\[
    D^-(\eta_u,\varphi)=0,\quad
    D^-(\eta_q,\varphi)=0,\quad
    D^+(\eta_v,\psi)=0.
\]
Consequently, the error equations reduce to
\begin{align}
    ((\xi_u)_t,\phi)+(\xi_v,\phi)
    &=
    ((\eta_u)_t,\phi)+(\eta_v,\phi)
    +H(f;u,u_h,\phi),
    \label{eq:fw_xi_d1_1}\\
    (\xi_v,\varphi)
    +D^-(\xi_q,\varphi)
    +D^-(\xi_u,\varphi)
    &=(\eta_v,\varphi),
    \label{eq:fw_xi_d1_2}\\
    (\xi_q,\psi)+D^+(\xi_v,\psi)
    &=(\eta_q,\psi).
    \label{eq:fw_xi_d1_3}
\end{align}

We now choose the test functions as follows:
\begin{enumerate}
    \item
    Take $\phi=\xi_u$ in \eqref{eq:fw_xi_d1_1}.

    \item
    Take $\varphi=-\xi_u,-\xi_q,\xi_v$
    in \eqref{eq:fw_xi_d1_2}, respectively.

    \item
    Take $\psi=\xi_u,\xi_q,\xi_v$
    in \eqref{eq:fw_xi_d1_3}, respectively.
\end{enumerate}

Adding the resulting identities and using
\eqref{eq:D-plus-energy},
\eqref{eq:D-antisymmetry}, and
\eqref{eq:D-minus-symmetry}
in Lemma~\ref{lem:D-properties},
we obtain, as in \cite[Lemma 2.4]{zhang2021},
the following energy identity:
\begin{equation}
    \frac12\frac{d}{dt}\|\xi_u\|^2
    +\|\xi_v\|^2+\|\xi_q\|^2
    +\frac12\sum_{j=1}^{N}
    \left(
        ([\xi_u]+[\xi_q])^2+[\xi_v]^2
    \right)_{j+\frac12}
    =
    \sum_{i=1}^{3}\Theta_i,
    \label{eq:fw_energy_d1}
\end{equation}
where
\[
\begin{aligned}
    \Theta_1
    ={}&-(\xi_u,\xi_q),\\
    \Theta_2
    ={}&(\eta_q+(\eta_u)_t,\xi_u)
    +(\eta_q-\eta_v,\xi_q)
    +(\eta_q+\eta_v,\xi_v),\\
    \Theta_3
    ={}&H(f;u,u_h,\xi_u).
\end{aligned}
\]

We now estimate $\Theta_1$, $\Theta_2$, and $\Theta_3$. 

First, by Young's inequality, we obtain
\begin{align*}
    \Theta_1
    &\le
    C\|\xi_u\|^2+\frac14\|\xi_q\|^2.
\end{align*}

Using the approximation properties of the projections 
and Young's inequality, we also obtain
\begin{align*}
    \Theta_2
    &\le
    Ch^{k+1}
    \big(
        \|\xi_u\|+\|\xi_q\|+\|\xi_v\|
    \big)\\
    &\le
    C\|\xi_u\|^2
    +\frac14\|\xi_q\|^2
    +\frac14\|\xi_v\|^2
    +Ch^{2k+2}.
\end{align*}

Here, we have used $\|(\eta_u)_t\|\le Ch^{k+1}$.
This follows from the approximation property of $P_h^-$,
since $(\eta_u)_t=P_h^-u_t-u_t$ and
$u_t=-f(u)_x-v\in L^\infty(0,T;H^{k+1}(\mathbb{T}))$
by $u\in L^\infty(0,T;H^{k+2}(\mathbb{T}))$ and
$v=(1-\partial_x^2)^{-1}u_x$.

Next, we estimate the nonlinear term $\Theta_3$.
Following the argument in \cite{zhang2021},
we decompose $\Theta_3$ as
\begin{equation*}
    \Theta_3=T_1+T_2,
    \label{eq:fw_theta3_decomposition}
\end{equation*}
where
\begin{align}
    T_1
    &=
    (f(u)-f(u_h),(\xi_u)_x)
    +
    \sum_{j=1}^{N}
    \Big[
        \big(f(u)-f(u_h^{\mathrm{ref}})\big)
        [\xi_u]
    \Big]_{j+\frac12},
    \label{eq:fw_T1}\\
    T_2
    &=
    \sum_{j=1}^{N}
    \Big[
        \big(f(u_h^{\mathrm{ref}})
        -\widehat{f}_h\big)
        [\xi_u]
    \Big]_{j+\frac12}.
    \label{eq:fw_T2}
\end{align}

Here, the reference value $u_h^{\mathrm{ref}}$
at each cell interface is chosen as
\begin{equation*}
    u_h^{\mathrm{ref}}
    =
    \begin{cases}
        u_h^+,
        &\text{if } f'(u)<0,\\
        u_h^-,
        &\text{if } f'(u)>0,\\
        \{u_h\},
        &\text{otherwise}.
    \end{cases}
    \label{eq:fw_reference_value}
\end{equation*}
The sign conditions on $f'(u)$ are required to hold
throughout both cells adjacent to the interface,
including the interface itself.

By \cite[Lemma 2.5, (2.25)]{zhang2021}, for $k\ge 1$,
we obtain
\begin{equation*}
    \Theta_3
    \le
    C\|\xi_u\|^2
    +Ch^{2k+\mu}
    +Ch^{-3/2}\|\xi_u\|^3.
    \label{eq:fw_theta3_d1}
\end{equation*}
Although it does not appear to be explicitly stated
in \cite{zhang2021}, in order to derive this estimate,
we need to impose the a priori assumption
\begin{equation}
    \label{eq:gbound}
    \|e_u(t)\|_{\infty}\leq 1,
    \qquad 0\le t\le T.
\end{equation}
Under this assumption, we obtain
\begin{equation*}
    \|u_h(t)\|_{\infty}\leq L,
    \qquad 0\le t\le T,
\end{equation*}
which in turn enables us to estimate nonlinear terms,
such as $f(u)-f(u_h)$, in terms of $f_{\max}^{(2)}$.
Fortunately, by employing a continuity argument,
we can ultimately dispense with the a priori
assumption \eqref{eq:gbound}.
The details will be provided at the end of the
proof of the theorem.

Substituting the above estimates into the energy
identity \eqref{eq:fw_energy_d1}, we obtain
the following differential inequality:
\begin{align}
    \frac12\frac{d}{dt}\|\xi_u\|^2
    \le
    Ch^{2k+\mu}
    +C\|\xi_u\|^2
    +Ch^{-3/2}\|\xi_u\|^3.
    \label{eq:fw_differential_inequality_d1}
\end{align}

\subsection*{Derivation of a differential inequality for (C1)}
Using the $L^2$ projection $P_h$,
we decompose the errors as
\[
\begin{aligned}
    e_u&=u-u_h=\xi_u-\eta_u,\\
    e_v&=v-v_h=\xi_v-\eta_v,\\
    e_q&=q-q_h=\xi_q-\eta_q,
\end{aligned}
\]
where
\[
\begin{aligned}
    \xi_u&=P_hu-u_h,
    &\eta_u&=P_hu-u,\\
    \xi_v&=P_hv-v_h,
    &\eta_v&=P_hv-v,\\
    \xi_q&=P_hq-q_h,
    &\eta_q&=P_hq-q.
\end{aligned}
\]

By consistency, the exact solution also satisfies
the equations
\eqref{eq:fw_c1_1}--\eqref{eq:fw_c1_3}.
Subtracting the equations for the numerical solution
from those for the exact solution, we obtain
\begin{align*}
    ((e_u)_t,\phi)+(e_v,\phi)
    &=H(f;u,u_h,\phi),\\
    (e_v,\varphi)
    +D^c(e_q,\varphi)
    +D^c(e_u,\varphi)
    &=0,\\
    (e_q,\psi)+D^c(e_v,\psi)
    &=0.
\end{align*}
Here, the form $H$ is defined by \eqref{eq:fw_H},
with the conservative numerical flux
\eqref{eq:fw_flux_f_c} used for $\widehat{f}_h$.

Substituting the error decompositions
$e_w=\xi_w-\eta_w$, $w\in\{u,v,q\}$,
into the above equations and using the orthogonality
properties of the $L^2$ projection,
\[
    (\eta_u,\phi)=0,\qquad
    ((\eta_u)_t,\phi)=0,\qquad
    (\eta_v,\varphi)=0,\qquad
    (\eta_q,\psi)=0,
\]
we obtain
\begin{align}
    ((\xi_u)_t,\phi)+(\xi_v,\phi)
    &=
    H(f;u,u_h,\phi),
    \label{eq:fw_xi_c1_1}\\
    (\xi_v,\varphi)
    +D^c(\xi_q,\varphi)
    +D^c(\xi_u,\varphi)
    &=
    D^c(\eta_q,\varphi)
    +D^c(\eta_u,\varphi),
    \label{eq:fw_xi_c1_2}\\
    (\xi_q,\psi)+D^c(\xi_v,\psi)
    &=
    D^c(\eta_v,\psi).
    \label{eq:fw_xi_c1_3}
\end{align}

We now choose the test functions as follows:
\begin{enumerate}
    \item
    Take $\phi=\xi_u$ in \eqref{eq:fw_xi_c1_1}.

    \item
    Take $\varphi=-\xi_u,-\xi_q,\xi_v$
    in \eqref{eq:fw_xi_c1_2}, respectively.

    \item
    Take $\psi=\xi_u,\xi_q,\xi_v$
    in \eqref{eq:fw_xi_c1_3}, respectively.
\end{enumerate}

Adding the resulting identities and using
\eqref{eq:D-central-energy} and
\eqref{eq:D-central-antisymmetry}
in Lemma~\ref{lem:D-properties},
we obtain the following energy identity:
\begin{align}
    \frac12\frac{d}{dt}\|\xi_u\|^2
    +\|\xi_v\|^2+\|\xi_q\|^2
    =
    \sum_{i=1}^{3}\widetilde{\Theta}_i,
    \label{eq:fw_energy_c1}
\end{align}
where
\[
\begin{aligned}
    \widetilde{\Theta}_1
    &=-(\xi_u,\xi_q),\\
    \widetilde{\Theta}_2
    &=
    D^c(\eta_q+\eta_u,-\xi_u-\xi_q+\xi_v)
    +D^c(\eta_v,\xi_u+\xi_q+\xi_v),\\
    \widetilde{\Theta}_3
    &=H(f;u,u_h,\xi_u).
\end{aligned}
\]

By the orthogonality of the $L^2$ projection,
we have, for any $w_h\in V_h^k$,
\[
    (\eta_w,(w_h)_x)=0,
    \qquad w\in\{u,v,q\}.
\]
Consequently,
\[
    D^c(\eta_w,w_h)
    =
    \sum_{j=1}^{N}
    \big(\{\eta_w\}[w_h]\big)_{j+\frac12}.
\]
Thus, $\widetilde{\Theta}_2$ can be expressed as
\begin{multline*}
    \widetilde{\Theta}_2
    =
    -\sum_{j=1}^{N}
    \Big[
        \big(
            \{\eta_q\}+\{\eta_u\}-\{\eta_v\}
        \big)
        [\xi_u+\xi_q]
    \Big]_{j+\frac12}
    +
    \sum_{j=1}^{N}
    \Big[
        \big(
            \{\eta_q\}+\{\eta_u\}+\{\eta_v\}
        \big)
        [\xi_v]
    \Big]_{j+\frac12}.
    \label{eq:fw_theta2_c1_boundary}
\end{multline*}
This corresponds to the equation in
\cite[Lemma 2.4, (2.22)]{zhang2021}.

Using Young's inequality, the Cauchy--Schwarz
inequality, the approximation properties of the
projections,
and the inverse inequalities, we obtain
\begin{align*}
    \widetilde{\Theta}_1
    &\le
    C\|\xi_u\|^2+\frac14\|\xi_q\|^2,\\
    \widetilde{\Theta}_2
    &\le
    C\big(
        \|\eta_u\|_{\Gamma_h}
        +\|\eta_v\|_{\Gamma_h}
        +\|\eta_q\|_{\Gamma_h}
    \big)
    \big(
        |\xi_u|_{\mathrm{J}}
        +|\xi_v|_{\mathrm{J}}
        +|\xi_q|_{\mathrm{J}}
    \big)\\
    &\le
    Ch^{k+\frac12}h^{-\frac12}
    \big(
        \|\xi_u\|+\|\xi_v\|+\|\xi_q\|
    \big)
    \notag\\
    &=
    Ch^k
    \big(
        \|\xi_u\|+\|\xi_v\|+\|\xi_q\|
    \big)
    \notag\\
    &\le
    C\|\xi_u\|^2
    +\frac14\|\xi_q\|^2
    +\frac14\|\xi_v\|^2
    +Ch^{2k}.
\end{align*}

Next, we estimate the nonlinear term
$\widetilde{\Theta}_3$.
As in the case of the dissipative LDG scheme,
we decompose it as
\[
    \widetilde{\Theta}_3=T_1+T_2,
\]
where $T_1$ and $T_2$ are defined by
\eqref{eq:fw_T1} and \eqref{eq:fw_T2}, respectively,
with $u_h^{\mathrm{ref}}=\{u_h\}$ and the conservative
numerical flux \eqref{eq:fw_flux_f_c} used for
$\widehat{f}_h$.

By \cite[Lemma 2.6, (2.26)]{zhang2021}, for $k\ge 2$,
we obtain
\begin{align*}
    \widetilde{\Theta}_3
    \le
    C\|\xi_u\|^2
    +Ch^{2k}
    +Ch^{-3/2}\|\xi_u\|^3.
\end{align*}
Note that we have also assumed \eqref{eq:gbound} here. 

Substituting the above estimates into the energy
identity \eqref{eq:fw_energy_c1}, we obtain
the following differential inequality:
\begin{align}
    \frac12\frac{d}{dt}\|\xi_u\|^2
    \le
    Ch^{2k}
    +C\|\xi_u\|^2
    +Ch^{-3/2}\|\xi_u\|^3.
    \label{eq:fw_differential_inequality_c1}
\end{align}

\subsection*{The proof of Theorem \ref{thm:FW}} 

We now apply Lemma \ref{thm:bootstrap} to prove 
the error estimates for (D1) and (C1).

The differential inequalities
\eqref{eq:fw_differential_inequality_d1} and
\eqref{eq:fw_differential_inequality_c1}
can be written in the unified form
\begin{align}
    \frac12\frac{d}{dt}\|\xi_u\|^2
    \le
    Ch^{2k+{\mu}}
    +C\|\xi_u\|^2
    +Ch^{-3/2}\|\xi_u\|^3. 
    \label{eq:fw_differential_inequality}
\end{align}

Setting $A(t)=\|\xi_u(t)\|^2$, we rewrite the differential inequality
\eqref{eq:fw_differential_inequality},
together with the initial estimate, as
\begin{equation}
    A'(t)
    \le
    C_1\bigl(
        h^{2k+{\mu}}
        +A(t)
        +h^{-3/2}A(t)^{3/2}
    \bigr),
    \qquad
    A(0)=0.
    \label{eq:fw_A_differential_inequality}
\end{equation}
Indeed, by the initial conditions
\eqref{eq:fw_d1_initial} and
\eqref{eq:fw_c1_initial},
we have $\xi_u(0)=0$ for both schemes.

This corresponds to the setting of
Lemma~\ref{thm:bootstrap} with
\begin{equation*}
    \nu=2k+{\mu},
    \quad
    \alpha=\frac32,
    \quad
    r=3,
    \quad
    \alpha_\ast=\frac32
\end{equation*}
and 
\begin{equation*}
 \frac{\nu}{2}-\alpha_\ast
=
    \begin{cases}
        k-\frac12>0,
        &\text{for \textup{(D1)} with $p$ odd},\quad k\ge 1,\\
        k-1>0,
        &\text{for \textup{(D1)} with $p$ even},\quad k\ge 2,\\
        k-\frac{3}{2}>0,
        &\text{for \textup{(C1)}},\quad k\ge 2.
    \end{cases}
\end{equation*}
Hence we are able to apply Lemma~\ref{thm:bootstrap}.

At this stage, we define $M$ by $M=\tilde{c}$ as in \eqref{eq:bootstrap-constant} with $c_0=1$, $c_1=C_1$, and $c_2=0$. 
Then, if $h$ is small so that \eqref{eq:fw-hsmall} is satisfied, we obtain
\begin{equation}
    \|\xi_u(t)\|^2
    \le M h^{2k+{\mu}},
    \qquad 0\le t\le T.
    \label{eq:fw_xi_estimate}
\end{equation}

On the other hand, by the approximation properties
of the projections
(Lemma~\ref{lem:projection_error_global}), we have
\[
    \|\eta_u\|\le Ch^{k+1}.
\]
Combining this estimate with \eqref{eq:fw_xi_estimate}, we deduce
\begin{equation}
\label{eq:FW-final}    
    \|u-u_h\|
    \le
    \|\xi_u\|+\|\eta_u\|
    \le
    Ch^{k+\frac{{\mu}}2}
    +Ch^{k+1}
    \le
    Ch^{k+\frac{{\mu}}2}.
\end{equation}

At this stage, we recall that the differential inequality
\eqref{eq:fw_differential_inequality} is derived under the boundedness of  the error in $L^\infty$ norm as \eqref{eq:gbound}. Hence, the estimate \eqref{eq:FW-final} is valid only under this assumption. We will remove this restriction below. Now we do not assume that \eqref{eq:gbound} holds. Regardless of this assumption, the approximation properties of the
projections and the inverse inequality yield
\[
 \|e_u(t)\|_{\infty}
 \leq Ch^{k+1/2}
      + Ch^{-1/2}A(t)^{1/2},\quad 0\le t\le T.
\]

Since $A(0)=0$, we have $\|e_u(0)\|_\infty\le Ch^{k+1/2}$; let
$h_0\in(0,1]$ be such that
\begin{equation}
    \label{eq:fw-h0}
    Ch^{k+1/2}+C\sqrt{M}\,h^{(\nu-1)/2}\le \frac12
    \qquad\text{for all } 0<h\le h_0,
\end{equation}
which is possible because $\nu=2k+\mu>1$, and $h_0$ depends only on the
quantities listed in Theorem~\ref{thm:FW}. For $0<h\le h_0$, we have $\|e_u(0)\|_\infty\le\frac12<1$. Then, by continuity, 
\[
 T_h^*
 = \sup\left\{
 t\in[0,T] \,\middle|\,
 \|e_u(s)\|_\infty\leq 1
 \text{ for all }s\in[0,t]
 \right\}>0.
\]

The proof developed above remains valid for $0\le t\le T_h^*$. That is, we obtain
\[
 \sup_{0\leq t\leq T_h^*} A(t)
 \leq M  h^\nu,
\]
where $M$ can be chosen independently
of $h$ and $T_h^*$, since $T_h^*\leq T$.
Consequently,
\[
 \sup_{0\leq t\leq T_h^*} \|e_u(t)\|_\infty
 \leq C h^{k+1/2}
      + C\sqrt{M}\,
        h^{(\nu-1)/2}.
\]
By \eqref{eq:fw-h0}, we deduce
\[
 \sup_{0\leq t\leq T_h^*} \|e_u(t)\|_\infty
 \leq \frac12
\]
for $0<h\le h_0$. 
By continuity and the definition of $T_h^*$,
we conclude that $T_h^*=T$.

Therefore, the error estimate \eqref{eq:FW-final} holds until the final time $t=T$ without assuming \eqref{eq:gbound}. This completes the proof of Theorem \ref{thm:FW}. 

%\newpage
\appendix 
\section{Remarks on the error analysis in some previous studies}
\label{sec:di-ap}

As mentioned in the Introduction, in \cite{liu2015local,tao2025local,zhang2021} the derivation of the desired error estimate \eqref{eq:bootstrap-conclusion} from the differential inequality \eqref{eq:bootstrap-differential}, together with
\eqref{eq:bootstrap-initial0} and \eqref{eq:bootstrap-initial},
is not sufficiently justified. 

Since the arguments in \cite{tao2025local, zhang2021} are based on those in \cite{liu2015local}, we restrict our discussion to the latter paper.

In \cite[(40), (41)]{liu2015local}, the authors derived 
\begin{gather}
\frac{d}{dt}\|w\|^2
\leq
C_1\left(
h^{2k+2}+\|w\|^2+h^{-3/2}\|w\|^3
\right),
\label{eq:lp-40}
\\
\|w(0)\|^2\leq C_2h^{2k+2},
\label{eq:lp-41}
\end{gather}
where $w=Q_h^{1/2}u-u_h$ in our notation. 
Then, by setting
\[
G(t)=h^{2k+2}
+\int_0^t \left(
\|w(\tau)\|^2+h^{-3/2}\|w(\tau)\|^3
\right)~d\tau,
\]
the authors obtain
\begin{equation*}
\|w(t)\|^2\leq CG(t)
\label{eq:lp-43}
\end{equation*}
and
\begin{equation}
G'(t)\leq C_*\left(G(t)+h^{-3/2}G(t)^{3/2}\right).
\label{eq:lp-44}
\end{equation}
There is no issue with the argument up to this point.

Furthermore, by integrating \eqref{eq:lp-44}, they obtain
\begin{equation*}
F\left(\frac{G(t)}{G(0)}\right)\leq C_*T,
\label{eq:lp-45}
\end{equation*}
where
\begin{equation*}
F(\eta)
=\int_1^\eta
\frac{d\xi}{\xi+h^{-3/2}\sqrt{G(0)}\xi^{3/2}}
=\int_1^\eta
\frac{d\xi}{\xi+h^{k-1/2}\xi^{3/2}}.
\label{eq:lp-46}
\end{equation*}
Immediately thereafter, the authors state that 
$F'(\eta)$ is uniformly (with respect to $h$) positive and bounded above by $1$ for all $\eta> 1$ and conclude that there exists a constant
$\widetilde C$ satisfying
\[
F(\widetilde C)=C_*T.
\]
We believe, however, that the justification for this conclusion
is insufficient.

In fact, by a change of variables and partial fraction decomposition, we obtain the following explicit expression for \(F\):
\[
    F(\eta)
    =
    2\log
    \frac{(1+\delta)\sqrt{\eta}}
         {1+\delta\sqrt{\eta}},
\]
where $\delta=h^{k-1/2}$. Hence, we have
\[
    \lim_{\eta\to\infty}F(\eta)
    =
    2\log\frac{1+\delta}{\delta}
    <\infty.
\]
Thus, the positivity and boundedness of $F'$
alone do not guarantee the existence of
$\widetilde C$ for an arbitrary $T>0$.

Nevertheless, since $\delta\to0$ as $h\to0$
for $k\ge1$, the argument can be justified
for sufficiently small $h$. 

Indeed, if $k\geq 1$, then $\delta=h^{k-1/2}\to 0$ as $h\to 0$.
Consequently, we have
\[
\lim_{h\to 0}2\log\frac{1+\delta}{\delta}
%\lim_{h\to 0}2\log\frac{1+h^{k-1/2}}{h^{k-1/2}}=
=\infty.
\]

Therefore, for any finite $T>0$, the equation
\[
F(\widetilde C)=C_*T
\]
admits a solution $\widetilde C$ provided that $h$ is sufficiently small.

This alone, however, is not sufficient.
To establish the desired error estimate, we must further show
that $\widetilde C$ is uniformly bounded with respect to $h$.

To this end, using the explicit expression for $F$ obtained above, we have
\[
2\log \frac{(1+\delta)\sqrt{\widetilde C}}
{1+\delta\sqrt{\widetilde C}}=C_*T.
\]
Solving this equation for $\widetilde C$, we obtain
\[
\widetilde C=
\left(
\frac{e^{C_*T/2}}
{1-\delta(e^{C_*T/2}-1)}
\right)^2.
\]
Here, if we assume that
\[
\delta(e^{C_*T/2}-1)\leq\frac12,
\]
or, equivalently,
\[
h^{k-1/2}(e^{C_*T/2}-1)\leq\frac12,
\]
then we have
\[
\widetilde C\leq 4e^{C_*T}.
\]
Note that the right-hand side is independent of $h$.

This completes the justification of the derivation of the desired error estimate from the differential inequality \eqref{eq:lp-40} and the initial estimate \eqref{eq:lp-41}. Note that this argument relies essentially on the explicit expression for $F$.

Alternatively, as discussed in this paper, Lemma~\ref{thm:bootstrap}
provides a direct justification of the desired
estimate from the differential inequality
and the initial error estimate in a quite unified way.

\section{Comments on Lemma \ref{thm:Qtheta_error_estimate}}
\label{ap:l34}

As stated, Lemma \ref{thm:Qtheta_error_estimate} is directly taken from \cite[Lemma 4.2]{liu2015local} and it is not explicitly stated whether the error estimate holds for
$\theta= 1/2$ there. For completeness, we state that their proof is valid at least for $\theta\ne 1/2$. 

Let $v\in H^{k+1}(\mathcal{T}_h)$. 
Following the argument in
\cite[Lemma 4.1]{liu2015local},
we first recall the derivation of a system of linear equations that
determines the projection $Q_h^\theta v$. 

Let $L_\ell$ denote the Legendre polynomial of degree
$\ell$ on the reference interval $\widehat I=(-1,1)$. We follow Rodrigues' expression 
\[
L_\ell(\xi)=\frac{1}{2^\ell \ell!}
\frac{d^\ell}{d\xi^\ell}(\xi^2-1)^\ell.
\]
Recall that 
\[
    L_\ell(1)=1,
    \qquad
    L_\ell(-1)=(-1)^\ell,
\]
and 
\[
    \int_{-1}^1 L_\ell(\xi)L_m(\xi)~d\xi
    =0
    \quad (\ell\ne m),\qquad 
    \int_{-1}^1 L_\ell(\xi)^2~d\xi
    =\frac{2}{2\ell+1}.
\]

On each cell $I_j$, we express the projection
$Q_h^\theta v$ in terms of the Legendre
polynomials as
\begin{equation*}
    (Q_h^\theta v)
    \left(x_j+\frac{h_j}{2}\xi\right)
    =
    \sum_{\ell=0}^k a_\ell^j L_\ell(\xi),
    \qquad \xi\in[-1,1],
    \label{eq:Qtheta_legendre_expansion}
\end{equation*}
where $a_\ell^j\in\mathbb R$,
$\ell=0,\ldots,k$, $j=1,\ldots,N$.

By the moment conditions \eqref{eq:generalized_GR_projection_a} in the definition of $Q_h^\theta$, we derive

\begin{equation}
    a_i^j
    =
    \frac{2i+1}{2}
    \int_{-1}^1
    v\left(x_j+\frac{h_j}{2}\xi\right)
    L_i(\xi)\,d\xi,
    \qquad i=0,\ldots,k-1.
    \label{eq:Qtheta_lower_coefficients}
\end{equation}

By the interface conditions \eqref{eq:generalized_GR_projection_b} in the definition of
$Q_h^\theta$, we have
\begin{equation*}
    \theta(Q_h^\theta v)^-_{j+\frac12}
    +(1-\theta)(Q_h^\theta v)^+_{j+\frac12}
    =
    \widehat{v}^\theta_{j+\frac12},
    \qquad j=1,\ldots,N,
    \label{eq:Qtheta_interface_condition}
\end{equation*}
where
\[
    \widehat{v}^\theta_{j+\frac12}
    =
    \theta v^-_{j+\frac12}
    +(1-\theta)v^+_{j+\frac12}.
\]

Since 
\[
(Q_h^\theta v)^-_{j+\frac12}=
    \sum_{\ell=0}^k a_\ell^j\quad \mbox{and}\quad  
    (Q_h^\theta v)^+_{j+\frac12}
    =
    \sum_{\ell=0}^k(-1)^\ell a_\ell^{j+1},
    \]
we obtain
\begin{equation}
    \theta
    \sum_{\ell=0}^k a_\ell^j
    +(1-\theta)
    \sum_{\ell=0}^k(-1)^\ell a_\ell^{j+1}
    =
    \widehat{v}^\theta_{j+\frac12},
    \qquad j=1,\ldots,N.
    \label{eq:Qtheta_coefficient_equations}
\end{equation}

Since the coefficients $a_\ell^j$,
$\ell=0,\ldots,k-1$, have already been determined
by \eqref{eq:Qtheta_lower_coefficients},
we can rewrite
\eqref{eq:Qtheta_coefficient_equations} as
\begin{equation}
    \theta a_k^j
    +(-1)^k(1-\theta)a_k^{j+1}
    =
    b_j,
    \qquad j=1,\ldots,N,
    \label{eq:Qtheta_highest_coefficients}
\end{equation}
where
\begin{equation*}
    b_j
    =
    \widehat{v}^\theta_{j+\frac12}
    -
    \theta
    \sum_{\ell=0}^{k-1}a_\ell^j
    -
    (1-\theta)
    \sum_{\ell=0}^{k-1}(-1)^\ell a_\ell^{j+1}.
    \label{eq:Qtheta_rhs}
\end{equation*}

Introducing $\boldsymbol a
    =
    (a_k^1,a_k^2,\ldots,a_k^N)^\top$ and $
    \boldsymbol b
    =
    (b_1,b_2,\ldots,b_N)^\top$, 
we can write \eqref{eq:Qtheta_highest_coefficients}
 as
\begin{equation*}
    A\boldsymbol a=\boldsymbol b,
    \label{eq:Qtheta_matrix_system}
\end{equation*}
where $A$ is the $N\times N$ circulant matrix
given by
\begin{equation*}
    A=\theta I+(-1)^k(1-\theta)S,
    \label{eq:Qtheta_shift_matrix}
\end{equation*}
with the $N\times N$ identity matrix $I$ and the $N\times N$ cyclic shift matrix $S$ defined by
\[
    S=
    \begin{pmatrix}
        0&1&0&\cdots&0\\
        0&0&1&\cdots&0\\
        \vdots&\vdots&\ddots&\ddots&\vdots\\
        0&0&\cdots&0&1\\
        1&0&\cdots&0&0
    \end{pmatrix}.
\]
Note that this system corresponds to
\cite[(21)]{liu2015local}, with $\theta$ and
$1-\theta$ interchanged to conform to our
definition of the numerical flux.

Let us now return to the proof of
\cite[Lemma 4.2]{liu2015local} and show that it is valid
at least for $\theta\neq 1/2$.
In the original proof, the argument establishing
the uniform boundedness of $A^{-1}$ with respect
to $N$ is not explicitly given. Since $S$ is an orthogonal matrix, we have 
\[
    \|A\boldsymbol{a}\|_2
    \ge
    \left|
        \theta\|\boldsymbol{a}\|_2
        -(1-\theta)\|S\boldsymbol{a}\|_2
    \right|
    =
    |2\theta-1|\|\boldsymbol{a}\|_2
\]
for any $\boldsymbol{a}\in\mathbb{R}^N$,
where $\|\cdot\|_2$ denotes the Euclidean norm.
Consequently, if $\theta\neq 1/2$, then $A$ is
invertible and
\[
    \|A^{-1}\|_2
    \le \frac{1}{|2\theta-1|},
\]
where $\|\cdot\|_2$ denotes the induced matrix norm.
In particular, this bound is independent of $N$.
However, under the present assumptions, this argument
does not apply to the case $\theta=1/2$.

\medskip

Below we present a counterexample for $\theta=1/2$. Thus, we show that, in the case $\theta=1/2$, the optimal
approximation property stated in
\cite[Lemma 4.2]{liu2015local} does not hold in general
under the assumption that $v\in H^{k+1}(\mathcal{T}_h)$.

Assume that the mesh is uniform, $k$ is even,
and $N$ is odd, with $h=1/N$.

For $\boldsymbol c=(c_1,\ldots,c_N)^\top
\in\mathbb R^N$ to be specified later, we define
a piecewise polynomial function $v_h\in H^{k+1}(\mathcal T_h)$ by
\begin{equation}
    v_h(x)
    =
    c_j L_{k+1}\left(\frac{2(x-x_j)}{h}\right),
    \quad x\in I_j,
    \quad j=1,\ldots,N.
    \label{eq:counterexample_v}
\end{equation}

By the orthogonality of the Legendre polynomials
and the moment conditions \eqref{eq:generalized_GR_projection_a}, the restriction of $Q_h^{1/2}v_h$
to each cell $I_j$ can be expressed as
\begin{equation}
    (Q_h^{1/2}v_h)(x)
    =
    a_j L_k\left(\frac{2(x-x_j)}{h}\right),
    \quad x\in I_j,
    \quad j=1,\ldots,N,
    \label{eq:counterexample_projection}
\end{equation}
where $a_j\in\mathbb R$.

Since $k$ is even and $k+1$ is odd, we have
$L_k(1)=L_k(-1)=1$, $L_{k+1}(1)=1$, and $L_{k+1}(-1)=-1$. 
It therefore follows from the interface conditions
in the definition of $Q_h^{1/2}$ that
\[
    \frac12(a_j+a_{j+1})
    =
    \frac12(c_j-c_{j+1}),
    \qquad j=1,\ldots,N,
\]
where the indices are interpreted periodically.

We rewrite
the above system in the matrix form
\begin{equation*}
    (I+S)\boldsymbol a
    =
    (I-S)\boldsymbol c.
    \label{eq:counterexample_matrix_system}
\end{equation*}

Since $N$ is odd, the matrix $I+S$ is invertible, and we have
\begin{equation}
    \boldsymbol a
    =
    R\boldsymbol c,
    \qquad
    R=(I+S)^{-1}(I-S).
    \label{eq:counterexample_R}
\end{equation}

The eigenvalues of $R$ are given by 
\[    \lambda_\ell(R)
    =
    \frac{1-e^{2\pi\sqrt{-1}\ell/N}}
         {1+e^{2\pi\sqrt{-1}\ell/N}}\\
    =
    -\sqrt{-1}\tan\frac{\pi\ell}{N},
    \qquad \ell=0,\ldots,N-1.
\]
Since $S$ is unitarily diagonalizable, so is $R$.
Therefore, the spectral norm of $R$ is given by
\begin{equation}
    \|R\|_2
    =
    \cot\frac{\pi}{2N}
    \sim\frac{2N}{\pi}
    \qquad\text{as }N\to\infty.
    \label{eq:counterexample_R_norm}
\end{equation}

We now choose $\boldsymbol c\in\mathbb R^N
\setminus\{0\}$ to be a right singular vector of $R$
corresponding to its largest singular value.
It then follows from
\eqref{eq:counterexample_R}
and \eqref{eq:counterexample_R_norm} that
\begin{equation}
    \|\boldsymbol a\|_2
    =
    \|R\boldsymbol c\|_2
    =
    \cot\frac{\pi}{2N}\|\boldsymbol c\|_2.
    \label{eq:counterexample_a_norm}
\end{equation}

On the other hand, we obtain from \eqref{eq:counterexample_v}
and \eqref{eq:counterexample_projection} that
\begin{align*}
    \|v_h-Q_h^{1/2}v_h\|^2
    &=
    \sum_{j=1}^N
    \frac h2
    \int_{-1}^1
    \left(
        c_jL_{k+1}(\xi)-a_jL_k(\xi)
    \right)^2\,d\xi\\
    &=
    \frac{h}{2k+3}\sum_{j=1}^Nc_j^2
    +
    \frac{h}{2k+1}\sum_{j=1}^Na_j^2\\
    &=
    \frac{h}{2k+3}\|\boldsymbol c\|_2^2
    +
    \frac{h}{2k+1}\|\boldsymbol a\|_2^2.
\end{align*}
Consequently, by \eqref{eq:counterexample_a_norm},
\begin{equation}
    \|v_h-Q_h^{1/2}v_h\|^2
    \ge
    \frac{h}{2k+1}
    \cot^2\frac{\pi}{2N}
    \|\boldsymbol c\|_2^2.
    \label{eq:counterexample_lower_bound}
\end{equation}

Furthermore, a scaling argument yields
\begin{align*}
    |v_h|_{H^{k+1}(\mathcal T_h)}^2
    %&=
    %\sum_{j=1}^N
    %\int_{I_j}|v_h^{(k+1)}(x)|^2\,dx\\
    &=
    \sum_{j=1}^N
    c_j^2
    \left(\frac2h\right)^{2k+2}
    \frac h2
    \int_{-1}^1
    |L_{k+1}^{(k+1)}(\xi)|^2\,d\xi
    =
    C_k^2h^{-2k-1}\|\boldsymbol c\|_2^2,
\end{align*}
where $C_k>0$ is a constant depending only on $k$.
Thus,
\begin{equation}
    h^{k+1}|v_h|_{H^{k+1}(\mathcal T_h)}
    =
    C_kh^{1/2}\|\boldsymbol c\|_2.
    \label{eq:counterexample_seminorm}
\end{equation}

Combining \eqref{eq:counterexample_lower_bound}
and \eqref{eq:counterexample_seminorm}, we obtain
\begin{equation*}
    \frac{
        \|v_h-Q_h^{1/2}v_h\|
    }{
        h^{k+1}|v_h|_{H^{k+1}(\mathcal T_h)}
    }
    \ge
    \frac{1}{C_k\sqrt{2k+1}}
    \cot\frac{\pi}{2N}
    \longrightarrow\infty
    \qquad\text{as }N\to\infty.
    \label{eq:counterexample_final}
\end{equation*}

This shows that there does not exist a constant $C>0$,
independent of $h$, such that
\[
    \|v-Q_h^{1/2}v\|
    \le
    Ch^{k+1}|v|_{H^{k+1}(\mathcal T_h)},
    \qquad
    \forall v\in H^{k+1}(\mathcal T_h).
\]
Thus, the optimal approximation property
\eqref{eq:Qtheta_error_estimate} does not hold
in general for $\theta=1/2$, even when the mesh
is uniform, $k$ is even, and $N$ is odd.

We emphasize, however, that the above counterexample
is constructed in the broken Sobolev space
$H^{k+1}(\mathcal T_h)$.
It does not rule out the possibility of recovering
the optimal order of approximation under an
additional assumption of global regularity, as stated in Lemma \ref{lem:central_projection_error}.

\section{Proof of Lemma \ref{lem:central_projection_error}}
\label{ap:central}

As discussed in the previous appendix, the main difficulty in establishing the optimal
approximation properties of the projection $Q_h^{1/2}$
is that the inverse of the associated circulant
matrix is not uniformly bounded with respect to $N$.
To overcome this difficulty, we exploit the
alternating structure of the entries of the
inverse matrix and the global regularity of
the function to be projected.
Our argument is motivated by the analysis in
\cite[Propositions 3.1 and 3.2]{MR3042569}
and \cite[Lemma 2.6]{MR3454363}.

\begin{proof}[Proof of Lemma \ref{lem:central_projection_error}]
The proof is divided into seven steps.

\noindent \emph{Step 1. Reduction to a system of linear equations.}
Following \cite[Lemma 2.6]{MR3454363},
we introduce 
\[
    E=Q_h^{1/2}v-P_h^-v,
\]
where $P_h^-$ is the Gauss--Radau projection
defined by \eqref{eq:GR_minus}. 
We then have the decomposition
\begin{equation}
    v-Q_h^{1/2}v
    =
    v-P_h^-v-E.
    \label{eq:central_projection_decomposition}
\end{equation}

Recall that $\widehat I=(-1,1)$ is the reference interval,
and that $L_\ell$ denotes the Legendre polynomial
of degree $\ell$ on $\widehat I$ as used in the previous appendix. 

Since the mesh is uniform, each cell $I_j$ is mapped
onto the reference interval by
\[
    x=x_j+\frac{h}{2}\xi,
    \qquad -1\le\xi\le1.
\]
For a function $v$ defined on $\mathbb{T}$, we set
\[
    \widetilde v_j(\xi)
    =
    v\left(x_j+\frac{h}{2}\xi\right).
\]

By the moment conditions \eqref{eq:generalized_GR_projection_a} and $P_h^-$, we have
\[
    (E,w)_{I_j}=0,
    \qquad
    \forall w\in\mathbb P^{k-1}(I_j).
\]
Hence, $E$ can be expressed as
\begin{equation}
    E(x)
    =
    a_jL_k\left(\frac{2(x-x_j)}{h}\right),\quad x\in I_j
    \label{eq:central_projection_E}
\end{equation}
where $a_j\in\mathbb R$.

On the other hand, by the interface conditions
\eqref{eq:generalized_GR_projection_b} and $P_h^-$,
we have
\[
    \{Q_h^{1/2}v\}_{j+\frac12}
    =
    v(x_{j+\frac12}),\qquad 
    (P_h^-v)^-_{j+\frac12}
    =
    v(x_{j+\frac12}).
\]
Consequently,
\[
    \{E\}_{j+\frac12}
    =
    \{Q_h^{1/2}v\}_{j+\frac12}
    -
    \{P_h^-v\}_{j+\frac12}
    =
    \frac12
    (v-P_h^-v)^+_{j+\frac12}.
\]

Since $k$ is even, we have
$L_k(1)=L_k(-1)=1$.
It therefore follows from
\eqref{eq:central_projection_E} that
\[
    \{E\}_{j+\frac12}
    =
    \frac12(a_j+a_{j+1}).
\]
Thus, setting $b_j
    =
    (1/2)(v-P_h^-v)^+_{j+\frac12}$, we obtain the system of linear equations
\begin{equation}
    \frac12(a_j+a_{j+1})=b_j,
    \qquad j=1,\ldots,N.
    \label{eq:central_projection_coefficient_system}
\end{equation}

We rewrite
\eqref{eq:central_projection_coefficient_system} as
\begin{equation}
    A\boldsymbol a=\boldsymbol b,
    \qquad
    A=\frac12(I+S),
    \label{eq:central_projection_matrix_system}
\end{equation}
where
$\boldsymbol a=(a_1,\ldots,a_N)^\top$ and $\boldsymbol b=(b_1,\ldots,b_N)^\top$. 

\medskip

\noindent \emph{Step 2. Estimates based on alternating sums.}
Since $N$ is odd and $S^N=I$, we have
\[
    (I+S)(I-S+S^2-\cdots+S^{N-1})
    =
    I+S^N
    =
    2I.
\]
Hence, $A$ is invertible, and its inverse is given by
\begin{equation}
    A^{-1}
    =
    \sum_{m=0}^{N-1}(-1)^mS^m.
    \label{eq:central_projection_matrix_inverse}
\end{equation}
In particular, the existence and uniqueness of
$Q_h^{1/2}v$ follow from
\eqref{eq:central_projection_matrix_system}.

Setting $N=2M+1$, we rewrite
\eqref{eq:central_projection_matrix_inverse} as
\begin{align*}
    A^{-1}
    &=
    I-S+S^2-S^3+\cdots
    +S^{2M-2}-S^{2M-1}+S^{2M}\\
    &=
    \sum_{m=0}^{M-1}S^{2m}(I-S)+S^{2M}.
\end{align*}
Therefore,
\begin{equation}
    \boldsymbol a
    =
    \sum_{m=0}^{M-1}
    S^{2m}(I-S)\boldsymbol b
    +
    S^{2M}\boldsymbol b.
    \label{eq:central_projection_alternating_sum}
\end{equation}

We denote by $\|\cdot\|_p$ the standard 
$p$ norm on $\mathbb R^N$, with $p=2,\infty$.
Since $S$ is a permutation matrix, we have
\[
    \|S^m\boldsymbol c\|_{p}
    =
    \|\boldsymbol c\|_{p},
    \qquad
    \forall\boldsymbol c\in\mathbb R^N,
    \quad p=2,\infty.
\]
Applying the triangle inequality to
\eqref{eq:central_projection_alternating_sum},
we obtain
\begin{align*}
    \|\boldsymbol a\|_{p}
    &\le
    \sum_{m=0}^{M-1}
    \|S^{2m}(I-S)\boldsymbol b\|_{p}
    +
    \|S^{2M}\boldsymbol b\|_{p}\\
    &=
    M\|(I-S)\boldsymbol b\|_{p}
    +
    \|\boldsymbol b\|_{p}\\
    &=
    \frac{N-1}{2}
    \|(I-S)\boldsymbol b\|_{p}
    +
    \|\boldsymbol b\|_{p}.
\end{align*}
Since $h=1/N$, this yields
\begin{equation}
    \|\boldsymbol a\|_{p}
    \le
    \|\boldsymbol b\|_{p}
    +
    Ch^{-1}\|(I-S)\boldsymbol b\|_{p},
    \qquad p=2,\infty.
    \label{eq:central_projection_alternating_estimate}
\end{equation}

The crucial point is that
\eqref{eq:central_projection_alternating_estimate}
does not require the uniform boundedness of $A^{-1}$.
Instead, it allows us to exploit the differences
between adjacent components of $\boldsymbol b$.

\medskip

\noindent \emph{Step 3. Estimates of the right-hand side vector.}
Let $\widehat P_k^-$ denote the Gauss--Radau
projection on the reference interval $\widehat I$.
We introduce the linear functional
\[
    \mathcal F(w)
    =
    \frac12(w-\widehat P_k^-w)(-1),
    \qquad w\in H^1(\widehat I).
\]
By the definition of $P_h^-$ and its invariance
under affine transformations, we have
\begin{equation}
    b_j=\mathcal F(\widetilde v_{j+1}).
    \label{eq:central_projection_b_functional}
\end{equation}

The functional $\mathcal F$ is bounded on
$W^{1,p}(\widehat I)$, $p=2,\infty$.
Moreover, since $\widehat P_k^-$ reproduces
polynomials of degree at most $k$, we have
\[
    \mathcal F(w)=0,
    \qquad
    \forall w\in\mathbb P^k(\widehat I).
\]
Hence, by the Bramble--Hilbert lemma (see, for example, \cite[Theorem 4.1.3]{ciarlet2002finite}),
\begin{equation}
    |\mathcal F(w)|
    \le
    C|w|_{W^{k+1,p}(\widehat I)},
    \qquad
    \forall w\in W^{k+1,p}(\widehat I),
    \quad p=2,\infty.
    \label{eq:central_projection_functional_bound}
\end{equation}

First, applying
\eqref{eq:central_projection_functional_bound}
with $p=2$ to $\widetilde v_{j+1}$ and using
a scaling argument, we obtain
\begin{equation*}
    |b_j|^2
    =
    |\mathcal F(\widetilde v_{j+1})|^2
    \le
    C|\widetilde v_{j+1}|_{H^{k+1}(\widehat I)}^2
    =
    C\left(\frac h2\right)^{2k+1}
    |v|_{H^{k+1}(I_{j+1})}^2.
\end{equation*}
Summing over all cells yields
\begin{equation}
    \|\boldsymbol b\|_{2}
    \le
    Ch^{k+\frac12}|v|_{H^{k+1}(\mathbb{T})}.
    \label{eq:central_projection_b_L2}
\end{equation}

Similarly, applying
\eqref{eq:central_projection_functional_bound}
with $p=\infty$, we obtain
\begin{equation*}
    |b_j|
    \le
    C|\widetilde v_{j+1}|_{W^{k+1,\infty}(\widehat I)}
    =
    C\left(\frac h2\right)^{k+1}
    |v|_{W^{k+1,\infty}(I_{j+1})}.
\end{equation*}
Taking the maximum over all cells yields
\begin{equation}
    \|\boldsymbol b\|_{\infty}
    \le
    Ch^{k+1}|v|_{W^{k+1,\infty}(\mathbb{T})}.
    \label{eq:central_projection_b_Linfty}
\end{equation}

\medskip

\noindent \emph{Step 4. Estimates of the differences between
adjacent components.} We now exploit the global regularity of $v$
to obtain an additional factor of $h$ in the
estimate of $(I-S)\boldsymbol b$.

By the linearity of $\mathcal F$ and
\eqref{eq:central_projection_b_functional},
we have
\[
    b_{j+1}-b_j
    =
    \mathcal F(
        \widetilde v_{j+2}-\widetilde v_{j+1}
    ).
\]
Since the mesh is uniform,
$x_{j+2}=x_{j+1}+h$, and hence
\begin{equation*}
    \widetilde v_{j+2}(\xi)
    -
    \widetilde v_{j+1}(\xi)
    =
    v\left(x_{j+1}+\frac h2\xi+h\right)
    -
    v\left(x_{j+1}+\frac h2\xi\right).
\end{equation*}
Here and below, $v$ is extended periodically
outside $I$.

Introducing the difference operator
\[
    \delta_hv(x)=v(x+h)-v(x),
\]
we can write
\[
    \widetilde v_{j+2}(\xi)
    -
    \widetilde v_{j+1}(\xi)
    =
    \delta_hv\left(x_{j+1}+\frac h2\xi\right).
\]

It follows from
\eqref{eq:central_projection_functional_bound}
with $p=2$ and a scaling argument that
\begin{equation*}
    |b_{j+1}-b_j|^2
    \le
    C|\widetilde v_{j+2}-\widetilde v_{j+1}|
    _{H^{k+1}(\widehat I)}^2
    =
    C\left(\frac h2\right)^{2k+1}
    |\delta_hv|_{H^{k+1}(I_{j+1})}^2.
\end{equation*}
Summing over all cells, we obtain
\begin{equation}
    \|(I-S)\boldsymbol b\|_{2}^2
    =
    \sum_{j=1}^N|b_{j+1}-b_j|^2
    \le
    Ch^{2k+1}
    |\delta_hv|_{H^{k+1}(\mathbb{T})}^2.
    \label{eq:central_projection_difference_L2}
\end{equation}

Since $v\in H^{k+2}(\mathbb{T})$,
we have
\[
    (\delta_hv)^{(k+1)}(x)
    =
    \int_0^h v^{(k+2)}(x+s)\,ds.
\]
By the Cauchy--Schwarz inequality, we obtain
\begin{align*}
    |\delta_hv|_{H^{k+1}(\mathbb{T})}^2
    \le h^2|v|_{H^{k+2}(\mathbb{T})}^2.
\end{align*}
Combining this estimate with
\eqref{eq:central_projection_difference_L2},
we arrive at
\begin{equation}
    \|(I-S)\boldsymbol b\|_{2}
    \le
    Ch^{k+\frac32}|v|_{H^{k+2}(\mathbb{T})}.
    \label{eq:central_projection_b_difference_L2}
\end{equation}

Next, applying
\eqref{eq:central_projection_functional_bound}
with $p=\infty$ and using a scaling argument,
we obtain
\begin{align*}
    |b_{j+1}-b_j|
    &\le
    C|\widetilde v_{j+2}-\widetilde v_{j+1}|
    _{W^{k+1,\infty}(\widehat I)}\\
    &=
    C\left(\frac h2\right)^{k+1}
    |\delta_hv|_{W^{k+1,\infty}(I_{j+1})}.
\end{align*}
Since $v\in W^{k+2,\infty}(\mathbb{T})$,
we have
\begin{align*}
    |\delta_hv|_{W^{k+1,\infty}(\mathbb{T})}
    =
    \left\|
        \int_0^h v^{(k+2)}(\cdot+s)\,ds
    \right\|_{L^\infty(\mathbb{T})}
    \le
    h|v|_{W^{k+2,\infty}(\mathbb{T})}.
\end{align*}
Consequently,
\[
    |b_{j+1}-b_j|
    \le
    Ch^{k+2}|v|_{W^{k+2,\infty}(\mathbb{T})}.
\]
Taking the maximum over all cells, we obtain
\begin{equation}
    \|(I-S)\boldsymbol b\|_{\infty}
    \le
    Ch^{k+2}|v|_{W^{k+2,\infty}(\mathbb{T})}.
    \label{eq:central_projection_b_difference_Linfty}
\end{equation}

We emphasize that the additional factor of $h$
in \eqref{eq:central_projection_b_difference_L2}
and \eqref{eq:central_projection_b_difference_Linfty}
compensates for the factor $h^{-1}$ appearing in
\eqref{eq:central_projection_alternating_estimate}.

\medskip

\noindent\emph{Step 5. Estimates of the coefficient vector.}
 Combining \eqref{eq:central_projection_alternating_estimate}
with \eqref{eq:central_projection_b_L2} and
\eqref{eq:central_projection_b_difference_L2},
we obtain
\begin{align*}
    \|\boldsymbol a\|_{2}
    &\le
    \|\boldsymbol b\|_{2}
    +
    Ch^{-1}\|(I-S)\boldsymbol b\|_{2}\\
    &\le
    Ch^{k+\frac12}|v|_{H^{k+1}(\mathbb{T})}
    +
    Ch^{-1}h^{k+\frac32}|v|_{H^{k+2}(\mathbb{T})}\\
    &=
    Ch^{k+\frac12}
    \left(
        |v|_{H^{k+1}(\mathbb{T})}
        +
        |v|_{H^{k+2}(\mathbb{T})}
    \right).
\end{align*}

By the periodicity of $v$, we can apply 
the Poincar\'e inequality $|v|_{H^{k+1}(\mathbb{T})}
    \le  C|v|_{H^{k+2}(\mathbb{T})}$. 
Therefore,
\begin{equation}
    \|\boldsymbol a\|_{2}
    \le
    Ch^{k+\frac12}|v|_{H^{k+2}(\mathbb{T})}.
    \label{eq:central_projection_a_L2}
\end{equation}

Similarly, combining
\eqref{eq:central_projection_alternating_estimate}
with \eqref{eq:central_projection_b_Linfty} and
\eqref{eq:central_projection_b_difference_Linfty},
we obtain
\begin{align*}
    \|\boldsymbol a\|_{\infty}
    &\le
    \|\boldsymbol b\|_{\infty}
    +
    Ch^{-1}\|(I-S)\boldsymbol b\|_{\infty}\\
    &\le
    Ch^{k+1}
    \left(
        |v|_{W^{k+1,\infty}(\mathbb{T})}
        +
        |v|_{W^{k+2,\infty}(\mathbb{T})}
    \right).
\end{align*}
Using the Poincar\'e inequality in $W^{1,\infty}(\mathbb{T})$
and the periodicity of $v$, we obtain

\begin{equation}
    \|\boldsymbol a\|_{\infty}
    \le
    Ch^{k+1}|v|_{W^{k+2,\infty}(\mathbb{T})}.
    \label{eq:central_projection_a_Linfty}
\end{equation}

\medskip

\noindent \emph{Step 6. Estimates of $E$ in the volume
and boundary norms.} By \eqref{eq:central_projection_E},
we have
\begin{equation*}
    \|E\|^2
    =
    \sum_{j=1}^N
    \frac h2 a_j^2
    \int_{-1}^1 L_k(\xi)^2\,d\xi
    =
    \frac{h}{2k+1}
    \sum_{j=1}^Na_j^2
    =
    \frac{h}{2k+1}
    \|\boldsymbol a\|_{2}^2.
\end{equation*}
It therefore follows from
\eqref{eq:central_projection_a_L2} that
\begin{equation}
    \|E\|
    \le
    Ch^{k+1}|v|_{H^{k+2}(\mathbb{T})}.
    \label{eq:central_projection_E_L2}
\end{equation}

Next, recalling that $L_k(1)=L_k(-1)=1$,
we have
\begin{align*}
    \|E\|_{\Gamma_h}^2
    &=
    \sum_{j=1}^N
    \left(
        |E^-_{j+\frac12}|^2
        +
        |E^+_{j+\frac12}|^2
    \right)\\
    &=
    \sum_{j=1}^N
    \left(
        |a_j|^2+|a_{j+1}|^2
    \right)
    =
    2\|\boldsymbol a\|_{2}^2.
\end{align*}
Thus, by \eqref{eq:central_projection_a_L2},
\begin{equation}
    \|E\|_{\Gamma_h}
    \le
    Ch^{k+\frac12}|v|_{H^{k+2}(\mathbb{T})}.
    \label{eq:central_projection_E_boundary}
\end{equation}

Finally, since $\|L_k\|_{L^\infty(\widehat I)}=1$,
we have $\|E\|_\infty
    =
    \max_{1\le j\le N}|a_j|
    =
    \|\boldsymbol a\|_{\infty}$.
Hence, by \eqref{eq:central_projection_a_Linfty},
\begin{equation}
    \|E\|_\infty
    \le
    Ch^{k+1}|v|_{W^{k+2,\infty}(\mathbb{T})}.
    \label{eq:central_projection_E_Linfty}
\end{equation}

\medskip

\noindent \emph{Step 7. Completion of the proof.} 
Combining the decomposition
\eqref{eq:central_projection_decomposition}
with \eqref{eq:central_projection_E_L2}
and \eqref{eq:central_projection_E_boundary},
and using Lemma \ref{lem:projection_error_global}, we obtain
\begin{align*}
    & \|v-Q_h^{1/2}v\|
    +h^{1/2}\|v-Q_h^{1/2}v\|_{\Gamma_h}\\
    &\le
    \|v-P_h^-v\|
    +h^{1/2}\|v-P_h^-v\|_{\Gamma_h}+\|E\|
    +h^{1/2}\|E\|_{\Gamma_h}\\
    &\le
    Ch^{k+1}
    \left(
        |v|_{H^{k+1}(\mathbb{T})}
        +
        |v|_{H^{k+2}(\mathbb{T})}
    \right)\\
    &\le
    Ch^{k+1}|v|_{H^{k+2}(\mathbb{T})},
\end{align*}
which proves \eqref{eq:central_projection_L2_error}.

Similarly, by \eqref{eq:central_projection_E_Linfty},
we obtain
\begin{align*}
    \|v-Q_h^{1/2}v\|_\infty
    &\le
    \|v-P_h^-v\|_\infty
    +
    \|E\|_\infty\\
    &\le
    Ch^{k+1}
    \left(
        |v|_{W^{k+1,\infty}(\mathbb{T})}
        +
        |v|_{W^{k+2,\infty}(\mathbb{T})}
    \right)\\
    &\le
    Ch^{k+1}|v|_{W^{k+2,\infty}(\mathbb{T})},
\end{align*}
where we have used
\[
    \|v-P_h^-v\|_\infty
    \le Ch^{k+1}|v|_{W^{k+1,\infty}(\mathbb{T})},
\]
which follows from Lemma~\ref{lem:projection_error_local} and the inequality
\[
    |v|_{H^{k+1}(I_j)}
    \le h_j^{1/2}
    |v|_{W^{k+1,\infty}(I_j)}.
\]
This proves \eqref{eq:central_projection_Linfty_error}
and completes the proof.

\end{proof}

\section{Remarks on the dissipative LDG scheme (D1)}
\label{app:D1}

We consider the dissipative LDG scheme (D1) in the case $p$ even and $k=1$. If this is the case, we have
\[
    \frac{\nu}{2}-\alpha_\ast=0,
\]
so that the condition for the applicability of
Lemma \ref{thm:bootstrap} is not satisfied; see the end of the proof of Theorem \ref{thm:FW} and Remark \ref{rem:D1}. 
The error estimate in this case therefore requires
a separate argument.

Indeed, when $k=1$ and ${\mu}=1$, we have
$\nu=3$.
Setting $B(t)=h^{-3}A(t)$, we reduce
the differential inequality
\eqref{eq:fw_A_differential_inequality} to
\begin{equation}
    B'(t)
    \le
    C_1\bigl(
        1+B(t)+B(t)^{3/2}
    \bigr),
    \qquad
    B(0)=0,
    \label{eq:fw_B_differential_inequality}
\end{equation}
which no longer involves the mesh size $h$.
Thus, the coefficient of the nonlinear term
does not become small as $h\to0$.

On the other hand, the solution of the comparison
equation
\[
    y'(t)=C_1\bigl(1+y(t)+y(t)^{3/2}\bigr),
    \qquad
    y(0)=0,
\]
blows up at the finite time
\[
    T^*
    =
    \int_{0}^{\infty}
    \frac{dy}{C_1\bigl(1+y+y^{3/2}\bigr)},
\]
which is independent of $h$.
Consequently, the differential inequality
\eqref{eq:fw_B_differential_inequality} alone
guarantees a uniform bound on $B(t)$, or equivalently,
the error estimate
\[
    \|\xi_u(t)\|^2\le Ch^3,
\]
only on time intervals $[0,T]$ with $T<T^*$.

It is worth noting that, in \cite{zhang2021},
the error estimate
\[
    \|u-u_h\|\le Ch^{k+\frac12}
\]
is claimed for the dissipative LDG scheme (D1)
with $p$ even and $k\ge 1$. 
We have carefully examined the proof of this inequality and 
\cite[Lemma~2.7]{zhang2021} and concluded that,
for essentially the same reasons as those discussed
in Appendix~\ref{sec:di-ap}, their argument establishes this error
estimate in the case $k=1$ only for
$T<(2\log2)/C$, where $C$ is independent of $h$.
In particular, their argument does not establish the error estimate
in this case for an arbitrary finite time $T>0$.

We emphasize that this is a limitation of the
proof technique and does not imply that the
error estimate itself is invalid.
Indeed, the numerical experiments reported in
\cite{zhang2021} indicate a convergence rate of order
$k+1$ even when $p$ is even.

To establish an error estimate for an arbitrary
finite time $T>0$ in this critical case,
a more refined analysis of the nonlinear term
appears to be necessary.
For instance, one possible approach would be
to replace the critical term
$h^{-3/2}\|\xi_u\|^3$
by a higher-order term that can be controlled
uniformly on any prescribed finite time interval.

\section*{Declaration of generative AI use}
In preparing this manuscript, the authors made extensive use of
ChatGPT (OpenAI) and Claude (Anthropic) to translate Japanese drafts into English and
to improve the clarity, style, and grammatical accuracy of the
English text throughout the manuscript.

In addition, the mathematical arguments presented in
Appendices~\ref{ap:l34} and \ref{ap:central} were developed on the basis of ideas and
reasoning initially proposed by ChatGPT. The authors carefully
examined each of these arguments, independently verified its
mathematical validity, and incorporated it into the manuscript
only after confirming its correctness.

The authors take full responsibility for the entire content
of this manuscript, including the mathematical arguments
and their presentation.

\section*{Acknowledgements}
This work was partially supported by JSPS KAKENHI Grant Number 26H02001 (Grant-in-Aid for Scientific Research (A)) and 26K22267 (Grant-in-Aid for Challenging Research (Exploratory)). 
\bibliographystyle{plain}
%\bibliography{refs}

\end{document}